\documentclass[11pt]{article}
\usepackage[utf8]{inputenc}

\usepackage{epsfig,epsf,fancybox}
\usepackage{amsmath}
\usepackage{amsthm}
\usepackage{amssymb}
\usepackage{color}
\usepackage{paralist}
\usepackage{appendix}

\usepackage[top=1in,bottom=1.2in,left=1in,right=1in,xetex]{geometry}

\usepackage[unicode=true,pdfusetitle,
bookmarks=true,bookmarksnumbered=true,bookmarksopen=true,bookmarksopenlevel=3,
breaklinks=false,pdfborder={0 0 1},backref=false,colorlinks=false]
{hyperref}

\numberwithin{equation}{section}

\newtheorem{theorem}{Theorem}[section]
\newtheorem{lemma}[theorem]{Lemma}
\newtheorem{assumption}{Assumption}
\newtheorem{problem}{Problem}

\def\endproof{\hfill $\Box$ \vskip 0.4cm}

\newcommand{\f}{\mathcal{F}}
\newcommand{\lr}{\mathcal{L}}
\newcommand{\sr}{\mathcal{S}}

\newcommand{\e}{\mathbb{E}}
\newcommand{\br}{\mathbb{R}}
\newcommand{\pr}{\mathcal{P}}
\newcommand{\brn}{{\mathbb{R}^n}}
\newcommand{\brnn}{{\mathbb{R}^{n\times n}}}
\newcommand{\brd}{{\mathbb{R}^d}}
\newcommand{\de}{\Delta}
\newcommand{\hv}{\widehat{v}}
\newcommand{\jr}{\mathcal{J}}
\newcommand{\argmin}{\mathop{\rm argmin}}

\allowdisplaybreaks[3]

\title{Mean Field Games with Forward-backward State Dynamics: Maximum Principle and Well-posedness}

\usepackage{authblk}

\author{Ziyu Huang\footnote{E-mail: ziyu.huang@hu-berlin.de}}

\affil{\small\it Department of Mathematics, Humboldt University Berlin}

\begin{document}

\maketitle

\begin{abstract}
In this article, we study mean field games (MFGs) in which the state dynamics of each player are governed by a system of distribution-dependent forward–backward stochastic differential equations (FBSDEs), extending the classical MFG framework where the state is typically described by a controlled SDE. The main contributions are twofold. First, we establish the necessary and sufficient stochastic maximum principle for this class of MFGs  by introducing the related adjoint FBSDEs, and we derive the resulting coupled forward-backward system. Second, we extend the continuation method in coefficients to accommodate the two-layer coupling of our system, and prove the well-posedness of this system, yielding the existence and uniqueness of the equilibrium solution. A novel monotonicity condition on the cost coefficient is introduced, which generalizes the standard assumptions from SDE-driven MFGs to the FBSDE-driven setting. The diffusion coefficient is allowed to be control-dependent, and non-degeneracy is not required. To the best of our knowledge, this is the first well-posedness result for MFGs with FBSDE state dynamics. \\



\end{abstract}


\section{Introduction}\label{sec:intro}

The concept of mean field games (MFGs) was proposed by Lasry and Lions in \cite{JM1,JM2} and, independently, by Huang, Caines and Malhamé in \cite{HM} under the name of Nash Certainty Equivalence. MFGs arise as the limit problem of symmetric, non-cooperative stochastic differential games with $N$ players. In such an $N$-player game, each player solves an optimal control problem in which the state dynamics and cost functional also depend on the states of the other players. The interaction among the players is weak, in that each player is influenced by the others only through the empirical distribution. Based on the theory of propagation of chaos \cite{10.1007/BFb0085169}, the Nash equilibrium of the $N$-player game is expected to have a convergence, provided the random noises of the players' state processes are independent and suitable symmetry conditions hold. The literature on this topic is extensive. For the HJB-FP system associated with MFGs, see \cite{CP1}; for probabilistic approaches to MFGs, see \cite{SA1,AB11,book_mfg,CJF}. We also refer the readers to \cite{AB10,CR} for mean field type control problems (also called McKean-Vlasov control problems). 

In standard MFGs, the state dynamics of each player are typically modeled as a controlled stochastic differential equation (SDE) whose coefficients depend on the equilibrium distribution; see, e.g.,  \cite{AB11,book_mfg}. In this article, we extend this formulation and consider MFGs where the state dynamics are governed by a controlled system of distribution-dependent forward–backward stochastic differential equations (FBSDEs). To that end, we first introduce the associated $N$-player game with forward–backward state dynamics. Let $(\Omega,\f,\mathbb{P})$ be a completed probability space on which $N$ independent Brownian motions $\{B^i_s,\  0\le s\le T,\ 1\le i\le N\}$ are defined. For each player $i$, the state processes $\left(X^i_s,Y^i_s,Z^i_s\right)$ are governed by the following controlled FBSDEs corresponding to a control process $v^i$:
\begin{align}\label{FBSDE^i}
    \left\{
    \begin{aligned}
        X^i_s=\ & \xi^i+\int_0^s b \left(r,X^i_r, \mu^N_r, v^i_r \right)dr + \int_0^s \sigma\left(r,X^i_r, \mu^N_r, v^i_r \right)dB^i_r,\\
        Y^i_s=\ & g\left(X^i_T, \mu^N_T \right) + \int_s^T f\left(r,X^i_r, Y^i_r,Z^i_r, m^N_r, v^i_r \right)dr -\int_s^T Z^i_r dB^i_r, \quad s\in[0,T],
    \end{aligned}
    \right.
\end{align}
where $\mu^N_s$ denotes the empirical distribution of $\left\{X^i_s,\ 1\le i\le N\right\}$, and $m^N_s$ denotes the empirical distribution of $\left\{\left(X^i_s,Y^i_s,Z^i_s\right),\ 1\le i\le N\right\}$, i.e.
\begin{align*}
    \mu^N_s(dx)= \frac{1}{N}\sum_{i=1}^N \delta_{X^i_s}(dx),\quad m^N_s(d(x,y,z))= \frac{1}{N}\sum_{i=1}^N \delta_{\left(X^i_s,Y^i_s,Z^i_s\right)}(d(x,y,z)),\quad s\in[0,T].
\end{align*}
The cost functional for the $i$-th player is given by
\begin{align*}
    J_i\left(v^i|\left(v^j\right)_{j\neq i}\right):= \e\bigg[\int_0^T h\left(s,X^i_s, Y^i_s,Z^i_s, m^N_s, v^i_s \right) ds  + \Phi\left(X_T^i,\mu^N_T\right)+\varphi\left(Y^i_0\right)\bigg].
\end{align*}
Players influence each other through the empirical measures $\mu^N$ and $m^N$, which is the key feature that renders this setup a game. Compared with standard $N$-player stochastic differential games, the forward–backward structure of the state dynamics in \eqref{FBSDE^i} makes the problem novel. We formulate our new MFG as the limit problem of the above $N$-player forward–backward game as $N \to \infty$: this limit problem is an optimal control problem for a single representative player, subject to an equilibrium condition involving the law of the forward–backward state processes. Let $\{B(t),\ 0\le t\le T\}$ be an $n$-dimensional  representative Brownian motion and $\xi$ be a representative initial condition. Our MFG can then be formulated as the following fixed-point problem. Given a distribution flow $m=\left\{m_s\in\pr_2(\brn\times\brn\times\brnn),\ 0\le s\le T\right\}$, denote its marginal distribution flow by $\mu_s(dx):=\int_{y\in\brn,z\in\brnn} dm_s(x,y,z)$. Consider the optimal control problem for FBSDEs with coefficients depending on the distribution flows $m$ and $\mu$:
\begin{align}
    &\begin{aligned} \label{cost^v}
        &\text{(Cost)}\qquad u\in \argmin_{v\in \lr_\f^2(0,T)} J(v|m):= \e\bigg[\int_0^T h\left(s,X^{m,v}_s, Y^{m,v}_s,Z^{m,v}_s , m_s, v_s \right) ds  \\
        &\qquad\qquad\qquad\qquad\qquad\qquad\qquad\qquad + \Phi\left(X_T^{m,v},\mu_T\right)+\varphi\left(Y^{m,v}_0\right)\bigg],
    \end{aligned} \\
    &\text{(State)}\qquad \left\{
    \begin{aligned}
        X^{m,v}_s=\ & \xi+\int_0^s b \left(r,X^{m,v}_r, \mu_r, v_r \right)dr + \int_0^s \sigma\left(r,X^{m,v}_r, \mu_r, v_r \right)dB_r,\\
        Y^{m,v}_s=\ & g\left(X^{m,v}_T, \mu_T \right) + \int_s^T f\left(r,X^{m,v}_r, Y^{m,v}_r,Z^{m,v}_r, m_r, v_r \right)dr -\int_s^T Z^{m,v}_r dB_r.
    \end{aligned}
    \right.  \label{FBSDE^v}
\end{align}
Given an optimal control $u$, we can define a new distribution flow as the joint law of the state processes under $u$. If the following consistency condition holds:
\begin{align}\label{consistent_condition}
    \text{(Consistent condition)}\qquad\qquad m_s=\lr\left(X^{m,u}_s,Y^{m,u}_s,Z^{m,u}_s\right),\qquad s\in[0,T],
\end{align}
then we call $(m,u)$ a solution of this FBSDE-driven MFG. To the best of our knowledge, the forward–backward nature in \eqref{FBSDE^v}, the dependence of $Y^{m,v},Z^{m,v}$ in the cost \eqref{cost^v}, and the consistent condition in \eqref{consistent_condition} together distinguish this MFG from existing models.

In the context of optimal control for SDEs, backward stochastic differential equations (BSDEs) commonly emerge as adjoint equations via the stochastic maximum principle \cite{peng1990general}; for their adjoint role in standard MFGs, see \cite{AB11,carmona2013probabilistic}. In contrast, our controlled state in \eqref{FBSDE^v} consists of a distribution-dependent SDE and a joint-distribution-dependent BSDE (not as an adjoint), distinguishing our setting from standard MFGs. In particular, the term $\varphi\left(Y^{m,v}_0\right)$ in the cost \eqref{cost^v} introduces considerable technical challenges, which precludes a straightforward extension of existing methods. For the motivation for studying optimal control problems driven by FBSDEs, see \cite{Oksendal2016} for the non-Markovian Merton problem of maximizing expected terminal utility; and also see \cite{MR4781585} for social planner problems in Merton-type investment–consumption models with heterogeneous Epstein–Zin preferences. These financial applications underscore the relevance of adopting FBSDEs as state dynamics. For theoretical results on the existence of an optimal control for a suitable reference stochastic system, see \cite{Buckdahn01062010}; see also \cite{Bahlali18082018} for an extension. For the establishment of the dynamic programming principle for optimal control problems of FBSDEs, we refer the reader to \cite{MR3205734}; for the stochastic maximum principle under different settings, see \cite{oksendal2010maximum,wang2018introduction}. Within the mean field theory, the formulation of distribution-dependent FBSDEs as state processes has gained further significance in financial mathematics; see \cite{MR4199898} for mean-variance portfolio selection, and \cite{Agram04032021} for optimal portfolio with mean field risk minimization. We refer to \cite{MR4587511,MR3952459,SHI2025106216} for the maximum principle results corresponding to the optimal control problems of McKean-Vlasov type FBSDEs under different settings. It is worth noting that existing studies primarily address mean field type (or McKean–Vlasov) control problems driven by FBSDEs, rather than MFGs driven by FBSDEs. In the former, the dynamics depend on the current joint law of the controlled forward-backward state, whereas in the game setting considered here, they depend on the equilibrium joint distribution. Moreover, most existing works focus on the maximum principle under various assumptions and applications. In contrast, this article contributes by establishing the well-posedness of the equilibrium solution, thereby filling a gap in the literature.

The main contributions of this article are twofold: (I) we derive the necessary and sufficient maximum principle for the MFG \eqref{cost^v}–\eqref{consistent_condition} and obtain the associated coupled system; (II) we establish the well-posedness of this system, thereby proving existence and uniqueness of the equilibrium solution $(m,u)$. Unlike standard MFGs, where the adjoint is a BSDE (see \cite{SA1,AB11,book_mfg}), in our control problem \eqref{cost^v}–\eqref{FBSDE^v}, the adjoint processes --- given $m$ --- consist of both an SDE and a BSDE (see \eqref{thm:P1_1}). Hence, the coupled forward–backward system arsing from the maximum principle includes two SDEs and two BSDEs (the state FBSDEs \eqref{FBSDE^v} and the adjoint FBSDEs \eqref{thm:P1_1}), plus the coupling condition (the optimality condition \eqref{thm:P1_2}) and the consistency condition \eqref{consistent_condition}. This makes our system highly non-standard and significantly more involved than in standard MFGs. For well-posedness, we use the continuation method in coefficients introduced in \cite{YH2,SP} for coupled FBSDEs under monotonicity; see also \cite{SA1,Huang-Tang} for its application in MFGs and \cite{AB10,CR} for that in McKean–Vlasov control problems. While prior work mainly treats mean field FBSDEs with one SDE and one adjoint BSDE, we extend the standard continuation method to handle our more complicated system containing \eqref{FBSDE^v} $\&$ \eqref{consistent_condition} $\&$ \eqref{thm:P1_1} $\&$ \eqref{thm:P1_2}. Well-posedness results of standard MFGs typically rely on suitable monotonicity conditions on costs --- e.g., Lasry–Lions monotonicity \cite{JM1,JM2,CDLL} or displacement monotonicity \cite{SA1,GW,GM,Huang-Tang}. For our new MFG, we introduce a novel monotonicity condition (Assumption~\ref{assump:monoto}). For $h$, we assume it splits into two parts: one satisfying a generalized displacement monotonicity with respect to the joint distribution, the other a strong convexity in state and control variables. Our condition can be interpreted as a generalization of the standard monotonicity assumptions from SDE-driven MFGs to those driven by FBSDEs. In this article, we assume linearity of state coefficients in state and control variables, while allowing nonlinearity in the distribution. The diffusion may be unbounded and control-dependent, with no non-degeneracy required. To our knowledge, this well-posedness result is new; and the linearity assumptions could be relaxed via the cone property as in \cite{AB13}.

The rest of the paper is organized as follows. In Section~\ref{sec:notation}, we introduce the notations, the problem formulation, and state the assumptions and main results. In Section~\ref{sec:maxi}, we prove the necessary and sufficient maximum principle for our MFG \eqref{cost^v}–\eqref{consistent_condition}. In Section~\ref{sec:well-posedness}, we prove the well-posedness of coupled forward-backward system arising from the maximum principle, and then prove existence and uniqueness of the equilibrium solution of our MFG. 

\section{Problem formulation and main results}\label{sec:notation}

\subsection{Preliminaries and notations}

Let $(\Omega,\f,\{\f_t,0\le t\le T\},\mathbb{P})$ be a completed filtered probability space, where the filtration is augmented by all $\mathbb{P}$-null sets, supporting an $n$-dimensional Brownian motion $\{B(t),\ 0\le t\le T\}$. For any $\xi\in L^2(\Omega,\f,\mathbb{P};\brn)$, we denote by $\lr(\xi)$ its law and by $\|\xi\|_2$ its $L^2$-norm. For $t\in[0,T]$, let $L^2_{\f_t}$ be the set of all $\f_t$-measurable, square-integrable $\brn$-valued random vectors. We denote by $\lr^2_{\f}(0,T)$ the family of all $\f$-progressively measurable processes $\alpha_\cdot=\{\alpha_t,\ 0\le t\le T\}$ such that $\e\left[\int_0^T |\alpha_t|^2dt\right]<\infty$, and by $\sr^2_{\f}(0,T)$ the family of all $\f$-adapted c\`adl\`ag processes such that $\e\left[\sup_{0\le t\le T} |\alpha_t|^2\right]<\infty$. Let $\mathcal{P}_{2}(\brn)$ denote the space of probability measures on $\brn$ with finite second moments, equipped with the $2$-Wasserstein metric: 
\begin{align*}
    W_2\left(m,m'\right):=\inf_{\pi\in\Pi\left(m,m'\right)}\sqrt{\int_{\brn\times\brn}\left|x-x'\right|^2\pi\left(dx,dx'\right)},
\end{align*}
where $\Pi\left(m,m'\right)$ is the set of joint probability measures with respective marginals $m$ and $m'$. We write $|m|_2:=\sqrt{\int_\brn |x|^2m(dx)}$. 

For notational convenience, throughout this article, we write $f|_{a}^b:=f(b)-f(a)$ for the difference of a functional $f$ evaluated at two points $b$ and $a$. In all proofs, $C(\alpha_1,\dots, \alpha_k)$ denotes a constant depending only on parameters $(\alpha_1,\dots, \alpha_k)$, whose value may vary from line to line.

\subsection{Problems, assumptions and main results}

Let the coefficients of the distribution-dependent SDE and BSDE in \eqref{FBSDE^v} be
\begin{align*}
    &b:[0,T]\times\brn\times\pr_2(\brn)\times\brd\to\brn,\qquad \sigma:[0,T]\times\brn\times\pr_2(\brn)\times\brd\to\brnn,\\
    &f:[0,T]\times\brn\times\brn\times\brnn\times\pr_2(\brn\times\brn\times\brnn)\times\brd\to\brn,\qquad g:\brn\times\pr_2(\brn)\to\brn;
\end{align*}
and those of the cost functional in \eqref{cost^v} be
\begin{align*}
    &h:[0,T]\times\brn\times\brn\times\brnn\times\pr_2( \brn\times\brn\times\brnn)\times\brd\to\br,\\
    &\Phi:\brn\times\pr_2(\brn)\to\br,\qquad \varphi:\brn\to\br.
\end{align*}
The initial condition satisfies $\xi\in L_{\f_0}^2$ with law $\lr(\xi)=\mu\in\pr_2(\brn)$. Given a distribution flow $m=\left\{m_s\in\pr_2(\brn\times\brn\times\brnn),\ 0\le s\le T\right\}$, we denote its marginal distribution flow by $\mu_s(dx):=\int_{y\in\brn,z\in\brnn} dm_s(x,y,z)$, with $\mu_0=\mu$. Let $\left(\mathbf{P}^{m}\right)$ denote the optimal control problem with controlled FBSDEs \eqref{FBSDE^v} and cost functional \eqref{cost^v}; and let $\left(\mathbf{P}_\text{MFG}\right)$ denote the mean field game defined as the fixed-point problem combining $\left(\mathbf{P}^{m}\right)$ with the consistency condition \eqref{consistent_condition}). 

The first goal of this paper is formulated as follows.

\begin{problem}\label{P1}
    Derive the necessary and sufficient maximum principle for $\left(\mathbf{P}_\text{MFG}\right)$.
\end{problem}

The following assumptions on the coefficients are required for Problem~\ref{P1}. Assumption~\ref{assump:linear} requires the state coefficients to be linear in the control and state variables, while allowing nonlinear dependence on the distribution. Assumption~\ref{assump:cost} contains convexity and suitable regularity conditions on the cost coefficients. The diffusion coefficient is also allowed to be control-dependent, and no non-degeneracy condition is imposed. The linearity of state coefficients in control and state is not needed for the necessary maximum principle, but is required for the sufficient part (as well as the well-posedness result to be addressed in Problem~\ref{P2}); for brevity, we assume it throughout. Such linearity assumptions are commonly used even in standard mean field theory; see, e.g., \cite{SA1,book_mfg} for standard MFGs and \cite{AB10,CR} for mean field type control problems. The linearity assumption is expected to be relaxed via the cone property, as demonstrated in \cite{AB13}.

\begin{assumption}[for $(b,\sigma,f,g)$]\label{assump:linear}
    The coefficients $b$, $\sigma$, $f$ and $g$ are linear in $(x,y,z,v)$. That is, for $(s,x,y,z,v)\in[0,T]\times\brn\times\brn\times\brnn\times\brd$ and  $m\in\pr_2\left(\brn\times\brn\times\brnn\right)$ with marginal distribution $\mu(dx):=\int_{y\in\brn,z\in\brnn} dm(x,y,z)$,
    \begin{align*}
        b\left(s,x,\mu,v\right)=\ & b_0(s,\mu)+b_1(s)x+b_2(s)v,\\
        \sigma^j(s,x,\mu,v)=\ & \sigma^j_0(s,\mu)+\sigma^j_1(s)x+\sigma^j_2(s)v,\quad 1\le j\le n,\\
        f(s,x,y,z,m,v)=\ & f_0(s,m)+f_1(s)x+f_2(s)y+\sum_{j=1}^n f^j_3(s)z^j+f_4(s)v,\\
        g(x,\mu)=\ & g_0(\mu)+g_1x.
    \end{align*}
    Here, $\sigma^j$ denotes the $j$-th column vector of $\sigma$, and $z^j$ the $j$-th column vector of $z$. The maps $b_0,\sigma^j_0:[0,T]\times\pr_2(\brn)\to\brn$ and $f_0:[0,T]\times\pr_2(\brn\times\brn\times\brnn)\to\brn$ are continuous in time and $L_m$-Lipschitz continuous in distribution variable. The maps $b_1,b_2,\sigma_1,\sigma_2,f_1,f_2,f^j_3,f_4:[0,T]\to\brnn$ are continuous and bounded by $L$. The map $g_0$ is $L_m$-Lipschitz continuous; and the matrix $g_1\in\brnn$ are bounded by $L$. Without loss of generality, we assume that $L_m\le L$. 
\end{assumption}

\begin{assumption}[for $(h,\Phi,\varphi)$]\label{assump:cost}
\text{ }
\begin{enumerate}[(i)]
    \item $\left(\textbf{Regularity}\right)$ The function $h$ is continuous and is differentiable in $(x,y,z,v)$, with the derivatives satisfying
        \begin{align*}
            &\left|(h_x,h_y,h_z,h_v)(s,x,y,z,m,v)\right|\le L\left(1+|x|+|y|+|z|+|m|_2+|v|\right),
        \end{align*}
    and being $L$-Lipschitz continuous in $(x,y,z,m,v)$. The function $\Phi$ is continuous and is differentiable in $x$, with the derivative satisfying
        \begin{align*}
            &|\Phi_x(x,\mu)|\le L\left(1+|x|+|\mu|_2\right),
        \end{align*}
    and being $L$-Lipschitz continuous in $(x,\mu)$. The function $\varphi$ is differentiable, with the derivative satisfying
        \begin{align*}
            &|\varphi_y(y)|\le L(1+|y|),
        \end{align*}
    and being $L$-Lipschitz continuous.
    
    \item $\left(\textbf{Convexity}\right)$ The function $h$ is convex in the following sense: there exists $\lambda>0$, such that for any $(s,m)\in[0,T]\times \pr_2\left(\brn\times\brn\times\brnn\right)$, $x^1,x^2,y^1,y^2\in\brn$, $z^1,z^2\in\brnn$ and  $v^1,v^2\in\brd$, 
    \begin{align*}
        &h\left(s,x^2,y^2,z^2,m,v^2\right)-h\left(s,x^1,y^1,z^1,m,v^1\right)\\
        \geq\ & h_x\left(s,x^1,y^1,z^1,m,v^1\right)^\top \left(x^2-x^1\right)+h_y\left(s,x^1,y^1,z^1,m,v^1\right)^\top \left(y^2-y^1\right)\\
        &+\sum_{j=1}^n h_{z^j}\left(s,x^1,y^1,z^1,m,v^1\right)^\top \left(z^{2,j}-z^{1,j}\right)\\
        & +h_v\left(s,x^1,y^1,z^1,m,v^1\right)^\top \left(v^2-v^1\right) +\lambda\left|v^2-v^1\right|^2.
    \end{align*}
    The terminal cost function $\Phi$ is convex in $x$, and the function $\varphi$ is convex in $y$. 
    \end{enumerate}    
\end{assumption}

We define the Lagrangian functional $L:[0,T]\times\brn\times\brn\times\brnn\times\pr_2({ \brn\times\brn\times\brnn})\times\brd\times\brn\times\brnn\times\brn\to\br$ as 
\begin{equation}\label{Lagrangian}
\begin{aligned}
    L(s,x,y,z,m,v,p,q,r):= \ & b\left(s,x,\mu,v\right)^\top p + \sum_{j=1}^n\sigma^j\left(s,x,\mu,v\right)^\top q^j  \\
    & -f(s,x,y,z,m,v)^\top r + h(s,x,y,z,m,v), 
\end{aligned}
\end{equation}
and the minimizer in $v$ of $L$ as 
\begin{align}\label{minimizer}
    \hv(s,x,y,z,m,p,q,r):=\argmin_{v\in\brd} L(s,x,y,z,m,v,p,q,r).
\end{align}
This is well-defined under the convexity assumptions on $h$ in \ref{assump:cost}-(ii). Here, \eqref{Lagrangian} generalizes standard MFG Lagrangian by including the additional term  $f(s,x,y,z,m,v)^\top r$, which arises naturally from the forward–backward structure of the state dynamics in \eqref{FBSDE^v}.

We now state our results for Problem~\ref{P1} as follows. 

\begin{theorem}\label{thm:P1}
    \textbf{(1)} Under Assumptions~\ref{assump:linear} and \ref{assump:cost}-(i), suppose that $(m,u)$ is a solution for the $\left(\mathbf{P}_\text{MFG}\right)$, with associated state processes $\left(X,Y,Z\right)\in\left(\sr_\f^2\times\sr_\f^2\times\lr_\f^2\right)(0,T)$, and and corresponding adjoint processes $\left(P,Q,R\right)\in \left(\sr_\f^2\times\lr_\f^2\times\sr_\f^2\right)(0,T)$ given by
    \begin{align}\label{thm:P1_1}
    \left\{
    \begin{aligned}
        P_s=\ & - g_1^\top  R_T +\Phi_x\left(X_T, m_T \right) + \int_s^T L_x\left(r,X_r,  Y_r,Z_r,P_r,Q_r,R_r, m_r, u_r\right)  dr  -\int_s^T Q_r dB_r, \\
        R_s=\ & -\varphi_y \left(Y_0\right) -\int_0^s L_y \left(r,X_r,  Y_r,Z_r,P_r,Q_r,R_r, u_r \right)dr \\
        &-\sum_{j=1}^n \int_0^s L_{z^j}\left(r,X_r,  Y_r,Z_r,P_r,Q_r,R_r, u_r \right)dB^j_r.
    \end{aligned}
    \right.
    \end{align}
    Then the following optimality condition holds:
    \begin{equation}\label{thm:P1_2}
        L_v\left(s,X_s,Y_s,Z_s,m_s,u_s,P_s,Q_s,R_s\right)=0,\quad  s\in[0,T],\ a.e., \quad \mathbb{P}-a.s..
    \end{equation}
    \textbf{(2)} Moreover, when Assumption~\ref{assump:cost}-(ii) also holds, if the coupled system containing \eqref{FBSDE^v} $\&$ \eqref{consistent_condition} $\&$ \eqref{thm:P1_1} $\&$ \eqref{thm:P1_2} has a unique solution 
    \begin{align*}
        (X,Y,Z,P,Q,R,u)\in \left(\sr_\f^2\times\sr_\f^2\times\lr_\f^2\times\sr_\f^2\times\lr_\f^2\times\sr_\f^2\times\lr_\f^2\right)(0,T),
    \end{align*}
    then, $(m,u)$ is the unique solution of $\left(\mathbf{P}_\text{MFG}\right)$. 
\end{theorem}

The adjoint system \eqref{thm:P1_1} comprises both an SDE and a BSDE, generalizing the standard MFG adjoint structure. For related results on adjoint mean field FBSDEs and necessary maximum principles for optimal control of McKean–Vlasov forward–backward systems under various settings, see \cite{MR4587511,MR4199898,MR3952459,SHI2025106216}. The proof of Theorem~\ref{thm:P1} will be given in Section~\ref{sec:maxi}.

By Theorem~\ref{thm:P1} and \eqref{minimizer}, we know that whenever System \eqref{FBSDE^v} $\&$ \eqref{consistent_condition} $\&$ \eqref{thm:P1_1} $\&$ \eqref{thm:P1_2} admits a unique adapted solution, it gives the unique solution for our MFG \eqref{cost^v}-\eqref{consistent_condition} in a feedback form:
\begin{align*}
    \left(m_s,u_s\right)=\big(\lr(X_s),\ \hv\left(s,X_s,Y_s,Z_s,\lr(X_s,Y_s,Z_s),P_s,Q_s,R_s\right)\big).
\end{align*}
Hence, the next objective of this paper is as follows.

\begin{problem}\label{P2}
    Establish the well-posedness of the coupled system containing \eqref{FBSDE^v} $\&$ \eqref{consistent_condition} $\&$ \eqref{thm:P1_1} $\&$ \eqref{thm:P1_2}, and therefore provide the unique solution of $\left(\mathbf{P}_\text{MFG}\right)$.
\end{problem}

Beyond regularity assumptions, well-posedness of standard MFGs often relies on monotonicity conditions such as Lasry–Lions monotonicity \cite{CDLL,JM1,JM2} or displacement monotonicity \cite{SA1,GW,GM}; also see \cite{AB12,GM} for more discussion on various monotonicity conditions for standard MFGs. For our new MFG with forward–backward state dynamics, we propose the following novel monotonicity condition on the cost coefficients. To keep the presentation concise, we incorporate the regularity and convexity conditions from Assumption~\ref{assump:cost} into the following assumption.

\begin{assumption}[monotonicity]\label{assump:monoto}
The functional $\varphi$ satisfies Assumption~\ref{assump:cost}. The functionals $h$ and $\Phi$ are of the forms
    \begin{align*}
        h(s,x,y,z,m,v)=\ & h^0(s,x,y,z,m)+h^1(s,x,y,z,m,v),\\
    \Phi(x,\mu)=\ & \Phi^0(x,\mu)+\Phi^1(x,\mu),
    \end{align*}
where the pairs $\left(h^0,\Phi^0\right)$ and $\left(h^1,\Phi^1\right)$ satisfy the following conditions, respectively:
\begin{enumerate}[(a)]
    \item $\left(\textbf{Monotonicity of }\left(h^0,\Phi^0\right)\right)$ The functional $h^0$ satisfies Assumption~\ref{assump:cost}-(i), and is convex in $(x,y,z)$, and it satisfies the following displacement monotonicity assumption: for any $s\in[0,T]$, $\xi,\xi',\eta,\eta'\in L^2(\Omega,\f,\mathbb{P};\brn)$ and $ \zeta,\zeta'\in L^2(\Omega,\f,\mathbb{P};\brnn)$, 
    \begin{align*}
        \e\bigg[&\left[h^0_x\left(s,\xi',\eta',\zeta',\lr\left(\xi',\eta',\zeta'\right)\right)-h^0_x\left(s,\xi,\eta,\zeta,\lr\left(\xi,\eta,\zeta\right)\right)\right]^\top \left(\xi'-\xi\right)\\
        &+\left[h^0_y\left(s,\xi',\eta',\zeta',\lr\left(\xi',\eta',\zeta'\right)\right)-h^0_y\left(s,\xi,\eta,\zeta,\lr\left(\xi,\eta,\zeta\right)\right)\right]^\top \left(\eta'-\eta\right)\\
        &+\sum_{j=1}^n\left[h^0_{z^j}\left(s,\xi',\eta',\zeta',\lr\left(\xi',\eta',\zeta'\right)\right)-h^0_{z^j}\left(s,\xi,\eta,\zeta,\lr\left(\xi,\eta,\zeta\right)\right)\right]^\top \left({\zeta'}^j-\zeta^j \right)\bigg] \geq 0.
    \end{align*}
    Similarly, $\Phi^0$ satisfies Assumption~\ref{assump:cost}, and satisfies: for any $\xi,\xi'\in L^2(\Omega,\f,\mathbb{P};\brn)$, 
    \begin{align*}
        \e\bigg[&\left[\Phi^0_x\left(\xi',\lr\left(\xi'\right)\right)-\Phi^0_x\left(\xi,\lr\left(\xi\right)\right)\right]^\top \left(\xi'-\xi\right)\bigg] \geq 0.
    \end{align*}
    \item $\left(\textbf{Strong-convexity of }\left(h^1,\Phi^1\right)\right)$ The functional $h^1$ satisfies Assumption~\ref{assump:cost}-(i), and its derivatives $\left(h^1_x,h^1_y,h^1_z\right)$ are $l_0$-Lipschitz continuous in $m$, and the derivative $h^1_v$ is $l$-Lipschitz continuous in $m$. Moreover, $h^1$ is strong convex in $(x,y,z,v)$ in the following sense: there exists $\lambda>0,\lambda_0\geq 0$, such that for any $(s,m)\in[0,T]\times \pr_2\left(\brn\times\brn\times\brnn\right)$, $x^1,x^2,y^1,y^2\in\brn$, $z^1,z^2\in\brnn$ and  $v^1,v^2\in\brd$, 
    \begin{align*}
        &h^1\left(s,x^2,y^2,z^2,m,v^2\right)-h^1\left(s,x^1,y^1,z^1,m,v^1\right)\\
        \geq\ & h^1_x\left(s,x^1,y^1,z^1,m,v^1\right)^\top \left(x^2-x^1\right)+h^1_y\left(s,x^1,y^1,z^1,m,v^1\right)^\top \left(y^2-y^1\right)\\
        &+\sum_{j=1}^n h^1_{z^j}\left(s,x^1,y^1,z^1,m,v^1\right)^\top \left(z^{2,j}-z^{1,j}\right) +h^1_v\left(s,x^1,y^1,z^1,m,v^1\right)^\top \left(v^2-v^1\right) \\
        &  + \lambda_0 \bigg(\left|x^2-x^1\right|^2 + \left|y^2-y^1\right|^2 + \sum_{j=1}^n \left|z^{2,j}-z^{1,j}\right|^2 \bigg) +\lambda\left|v^2-v^1\right|^2.
    \end{align*}
    Similarly, $\Phi^1$ satisfies Assumption~\ref{assump:cost}-(i) with its derivative $\Phi^1_x$ being $l_0$-Lipschitz continuous in $m$; and for any $m\in \pr_2\left(\brn\times\brn\times\brnn\right)$ and $x^1,x^2\in\brn$, 
    \begin{align*}
        &\Phi^1\left(x^2,m\right)-\Phi^1\left(x^1,m\right) \geq \Phi^1_x\left(x^1,m\right)^\top \left(x^2-x^1\right) + \lambda_0 \left|x^2-x^1\right|^2.
    \end{align*}
    Moreover, the following parameter condition holds:
    \begin{equation}\label{assmp:condition}
        \lambda_0\geq \frac{\sqrt{n+2}}{2}l_0,\qquad \lambda> \left\{ 
    \begin{aligned}
        &0, \qquad \text{when $l=0$ and $\lambda_0=\frac{\sqrt{n+2}}{2}l_0$};\\
        &\frac{l^2}{8\left(2\lambda_0-\sqrt{n+2}l_0\right)}, \qquad \text{else}.
    \end{aligned}\right.
    \end{equation}
\end{enumerate}
\end{assumption}

In Assumption~\ref{assump:monoto}, we allow $h$ to be split into two parts: one satisfying a generalized displacement monotonicity with respect to the joint distribution, and the other a strong convexity in the state and control variables. This generalized monotonicity condition involves derivatives of $h$ with respect to both the forward and backward state variables, as well as the joint distribution, thereby extending standard monotonicity from SDE-driven to FBSDE-driven MFGs.

The main result of this article is stated as follows.

\begin{theorem}\label{thm:P2}
	Under Assumptions~\ref{assump:linear} and \ref{assump:monoto}, there exists a positive constant $\delta(L,T)$ depending only on $(L,T)$, such that when the following condition holds true
    \begin{equation}\label{thm:P2_1}
    \left\{\begin{aligned}
        &L_m\left(2\lambda\right)^{-1} <  \delta(L,T), \qquad \text{when $l=0$ and $\lambda_0=\frac{\sqrt{n+2}}{2}l_0$};\\
        &L_m\left(2\lambda-\frac{l^2}{4\left(2\lambda_0-\sqrt{n+2}l_0\right)}\right)^{-1} <  \delta(L,T), \qquad \text{else},
    \end{aligned}\right.
    \end{equation}
    then, the coupled system containing \eqref{FBSDE^v} $\&$ \eqref{consistent_condition} $\&$ \eqref{thm:P1_1} $\&$ \eqref{thm:P1_2} has a unique solution 
    \begin{align*}
        (X,Y,Z,P,Q,R,u)\in \left(\sr_\f^2\times\sr_\f^2\times\lr_\f^2\times\sr_\f^2\times\lr_\f^2\times\sr_\f^2\times\lr_\f^2\right)(0,T);
    \end{align*}  
    and $(u,m)$ is the unique solution for  $\left(\mathbf{P}_\text{MFG}\right)$. In particular, when $L_m=0$, then \eqref{thm:P2_1} holds naturally, and we have the global-in-time solvability.
\end{theorem}

Theorem~\ref{thm:P2} provides both the well-posedness of the coupled forward–backward system consisting of \eqref{FBSDE^v}, \eqref{consistent_condition}, \eqref{thm:P1_1}, and \eqref{thm:P1_2}, and the existence and uniqueness of a solution to our new MFG $\left(\mathbf{P}_\text{MFG}\right)$. Moreover, when the state coefficients are independent of the distribution variable, we obtain global-in-time well-posedness; this is a standard assumption in the literature on global solvability, even for standard MFGs with purely forward state dynamics (see, e.g., \cite{SA1,book_mfg}). Our results recover the solvability results for standard MFGs (see, e.g., \cite{AB11}) as special cases. The proof of Theorem~\ref{thm:P2} will be given in Section~\ref{sec:well-posedness}.

\section{Solvability of Problem~\ref{P1}}\label{sec:maxi}

In this section, we solve Problem~\ref{P1} and prove Theorem~\ref{thm:P1}. Given a distribution flow $m$ (we denote by $\mu$ its marginal) and a control $v\in\lr_\f^2(0,T)$, under Assumption~\ref{assump:linear}, the well-posedness of the forward state process $X^{m,v}$ in \eqref{FBSDE^v} follows from standard arguments for SDEs, and the following estimate holds
\begin{align}\label{SDE:bound}
    \e\left[\sup_{s\in[0,T]}\left|X^{m,v}_s\right|^2\right]\le C(L,T) \e\left[1+|\mu_0|_2^2+\int_0^T \left(\left|\mu_s\right|_2^2 +\left|v_s\right|^2 \right) ds\right].
\end{align}
Then, given $m_s$, $v_s$ and $X^{m,v}_s$, the backward state processes $\left(Y^{m,v},Z^{m,v}\right)$ are well-defined under the regularity conditions on $(f,g)$ (see \cite{MR1696772} for standard arguments on BSDEs); and by using \eqref{SDE:bound}, we obtain 
\begin{align}
    &\e\left[\sup_{s\in[0,T]}\left|Y^{m,v}_s\right|^2+\int_0^T \left|Z^{m,v}_s\right|^2 ds \right]\notag\\
    \le\ & C(L,T) \e\left[1+\left|\mu_0\right|_2^2 +\left|X^{m,v}_T\right|^2 +\int_0^T \left(\left|m_s\right|_2^2+|v_s|^2 + \left|X^{m,v}_s\right|^2\right)ds \right] \notag\\
    \le\ & C(L,T) \e\left[1+|\mu_0|_2^2  +\int_0^T \left(\left|m_s\right|_2^2+|v_s|^2 \right)ds \right]. \label{BSDE:bound}
\end{align}

Suppose that $u$ is an optimal control for $\left(\mathbf{P}^{m}\right)$, and let $\left(P^m,Q^m,R^m\right)$ be the corresponding adjoint processes defined as in FBSDE \eqref{thm:P1_1}, where the superscript $m$ indicates their dependence on the distribution flow $m$. For notational convenience, we write $\Theta^m_s:=\left(X^m_s,Y^m_s,Z^m_s\right):=\left(X^{m,u}_s,Y^{m,u}_s,Z^{m,u}_s\right)$ (the state processes corresponding to the optimal control $u$). We have the following well-posedness result for \eqref{thm:P1_1}; for related results on adjoint processes in optimal control problems for McKean-Vlasov type FBSDEs in other settings, see \cite[Equation (10)]{MR4587511}, \cite[Equation (5.8)]{MR4199898}.

\begin{lemma}\label{lem:wellposedness_adjoint}
    Under Assumptions~\ref{assump:linear} and \ref{assump:cost}-(i), given a distribution flow $m$, the adjoint system \eqref{thm:P1_1} has a unique solution $\left(P^m,Q^m,R^m\right)\in\left(\sr_\f^2\times\lr_\f^2\times\sr_\f^2\right)(0,T)$, and it satisfies 
    \begin{equation}\label{lem:wellposedness_adjoint_0}
        \begin{aligned}
            \e\bigg[\sup_{s\in[0,T]}\left|R^m_s\right|^2\bigg]\le\ &  C(L,T)\; \e\left[1+|\mu_0|_2^2+\int_0^T \left(|m_s|_2^2 +|u_s|^2\right) ds\right],\\
            \e\left[\sup_{s\in[0,T]}\left|P^m_s\right|^2+\int_0^T \left|Q^m_s\right|^2 ds \right] \le\ & C(L,T)\; \e\left[1+|\mu_0|_2^2+|\mu_T|_2^2+\int_0^T \left(|m_s|_2^2 +|u_s|^2\right) ds\right]. 
        \end{aligned}
    \end{equation}
\end{lemma}

\begin{proof}
In view of \eqref{Lagrangian} and Assumption~\ref{assump:linear}, the equation for the forward adjoint process $R^m$ also writes 
\begin{align*}
    R^m_s= \ & -\varphi_y \left(Y^m_0\right) + \int_0^s \left[ f_2(r)^\top R^m_r  -h_y \left(r,\Theta^m_r,m_r, u_r \right) \right] dr \\
    &+\sum_{j=1}^n \int_t^s \left[f^j_3(r)^\top R^m_r  - h_{z^j}\left(r,\Theta^m_r,m_r, u_r \right)  \right] dB^j_r.
\end{align*}
With the processes $m$, $u$ and $\Theta^m$ being given, this equation is a linear SDE for $R^m$, which has a unique adapted solution; and by using Assumption \ref{assump:cost}-(i), we have 
\begin{align}\label{lem:wellposedness_adjoint_1}
    \e\bigg[\sup_{s\in[0,T]}\left|R^m_s\right|^2\bigg]\le C(L,T)\; \e\left[1+\left|Y^m_0\right|^2+\int_0^T \left(|m_s|_2^2 +|u_s|^2+\left|\Theta^m_s\right|^2\right) ds\right].
\end{align}
Similarly, the BSDE for $\left(P^m,Q^m\right)$ also writes
\begin{align*}
    P^m_s=\ & -\int_s^T Q^m_r dB_r - g_1^\top  R^m_T +\Phi_x\left(X^m_T, \mu_T \right) \\
    &+ \int_s^T \bigg\{b_1(r)^\top P^m_r +\sum_{j=1}^n \sigma^j_1(r)^\top Q^{m,j}_r -f_1(r)^\top R^m_r  + h_x\left(r,\Theta^m_r, m_r, u_r\right)  \bigg\} dr. 
\end{align*}
With the processes $m$, $u$, $\Theta^m$ and $R^m$ being given, this equation is a linear BSDE for $\left(P^m,Q^m\right)$, which has a unique adapted solution. By using standard argument for BSDEs (see \cite{MR1696772} for instance), Assumption \ref{assump:cost}-(i) and \eqref{lem:wellposedness_adjoint_1}, we have 
\begin{align}
    & \e\left[\sup_{s\in[0,T]}\left|P^m_s\right|^2+\int_0^T \left|Q^m_s\right|^2 ds \right] \notag \\
    \le\ & C(L,T)\; \e\left[1+|\mu_T|_2^2+\left|X^m_T\right|^2+\left|R^m_T\right|^2+\int_0^T \left(|m_s|_2^2 +|u_s|^2+\left|\Theta^m_s\right|^2+\left|R^m_s\right|^2\right) ds\right]\notag  \\
    \le\ & C(L,T)\; \e\left[1+|\mu_T|_2^2+\left|X^m_T\right|^2+\left|Y^m_0\right|^2+\int_0^T \left(|m_s|_2^2 +|u_s|^2+\left|\Theta^m_s\right|^2\right) ds\right]. \notag
\end{align}
Substituting \eqref{SDE:bound} and \eqref{BSDE:bound} into \eqref{lem:wellposedness_adjoint_1} and the last inequality, we obtain \eqref{lem:wellposedness_adjoint_0}.
\end{proof}

We now prove the necessary part of the maximum principle for the MFG defined by \eqref{cost^v}–\eqref{consistent_condition} (i.e., Theorem~\ref{thm:P1} (1)), using the adjoint FBSDE system \eqref{thm:P1_1}.\\

\textit{Proof of Theorem~\ref{thm:P1} (1):} 
Let $v\in \lr_\f^2(0,T)$ be any other admissible control for $\left(\mathbf P^{m}\right)$, and set $\de v:=v-u$. For any $\epsilon\in(0,1)$, we introduce the difference process $v^\epsilon:=u+\epsilon\de v$ which is also an admissible control in $\lr_\f^2(0,T)$ for $\left(\mathbf{P}^{m}\right)$, and denote by $\left(X^{m,v^\epsilon},Y^{m,v^\epsilon},Z^{m,v^\epsilon}\right)$ the corresponding state processes. We also define by the processes
\begin{align*}
    \de X^\epsilon:=\frac{X^{m,v^\epsilon}-X^m}{\epsilon},\quad \de Y^\epsilon:=\frac{Y^{m,v^\epsilon}-Y^m}{\epsilon},\quad \de Z^\epsilon:=\frac{Z^{m,v^\epsilon}-Z^m}{\epsilon},
\end{align*}
and denote by $\de \Theta^\epsilon:=\left(\de X^\epsilon,\de Y^\epsilon,\de Z^\epsilon \right)$. under Assumption~\ref{assump:linear}, the processes $\de \Theta^\epsilon$ satisfy the following linear FBSDEs
\begin{align*}
    \de X^\epsilon_s=\ & \int_0^s \left[b_1(r) \de X^\epsilon_r +b_2(r) \de v_r \right] dr + \int_0^s \left[\sigma_1(r) \de X^\epsilon_r +\sigma_2(r) \de v_r \right] dB_r,\\
    \de Y^\epsilon_s=\ & g_1 \de X^\epsilon_T+ \int_s^T \bigg[ f_1(r) \de X^\epsilon_r + f_2(r) \de Y^\epsilon_r + \sum_{j=1}^n f_3^j(r) \de Z^{\epsilon,j}_r  +f_4(r) \de v_r \bigg]dr -\int_s^T \de Z^\epsilon_r dB_r.
\end{align*}
Analogously to \eqref{SDE:bound} and \eqref{BSDE:bound}, we have the following estimate
\begin{align*}
    &\e\left[\sup_{s\in[0,T]}\left|\de X^\epsilon_s\right|^2+\sup_{s\in[0,T]}\left|\de Y^\epsilon_s\right|^2+\int_0^T \left|\de Z^\epsilon_s\right|^2 ds \right] \le C(L,T) \e\left[\int_0^T \left|\de v_s\right|^2  ds\right]. 
\end{align*}
By using the regularity conditions on $h$ in Assumption \ref{assump:cost}-(i) and the last estimate, we can compute that 
\begin{align}
    \frac{d}{d\epsilon}J(u+\epsilon\de v|m)\bigg|_{\epsilon=0} =\ & \e\bigg\{\int_0^T \bigg[ h_x\left(s,\Theta^m_s, m_s, u_s\right)^\top \de X^\epsilon_s+h_y\left(s,\Theta^m_s,m_s,u_s\right)^\top \de Y^\epsilon_s \notag \\
    &\qquad\qquad +\sum_{j=1}^n h_{z^j}\left(s,\Theta^m_s,m_s, u_s\right)^\top \de Z^{\epsilon,j}_s +h_v\left(s,\Theta^m_s,m_s,u_s\right)^\top \de v_s  \bigg] ds \notag \\
    &\qquad +\Phi_x \left(X^m_T,\mu_T\right)^\top \de X^\epsilon_T + \varphi_y \left(Y^m_0\right)^\top \de Y^\epsilon_0  \bigg\}. \label{lem:dJ_1}
\end{align}
By applying It\^o's formula for $\left(P^m_s\right)^\top \de X^\epsilon_s$ and taking expectation, we have
\begin{align}
    \e\left[\left(P^m_T\right)^\top \de X^\epsilon_T \right]= \e \int_0^T \bigg\{ & \bigg[ b_2(s)^\top P^m_s+ \sum_{j=1}^n\sigma^j_2(s)^\top Q^{m,j}_s \bigg]^\top \de v_s \notag\\
    &+ \bigg[ f_1(s)^\top R^m_s - h_x\left(s,\Theta^m_s,m_s, u_s\right)  \bigg]^\top \de X^\epsilon_s \bigg\} ds. \label{lem:dJ_2-1}
\end{align}
Similarly, by applying It\^o's formula for $\left(\de Y^\epsilon_s\right)^\top R^m_s$ and taking expectation, we have 
\begin{align}
    &\e\left[\left(\de Y^\epsilon_T\right)^\top  R^m_T-\left(\de Y^\epsilon_0\right)^\top  R^m_0\right] \notag \\
    =\ & -\e\int_0^T \bigg[ \left(R^m_s\right)^\top f_1(s) \de X^\epsilon_s + \left(R^m_s\right)^\top f_4(s) \de v_s \notag\\
    &\qquad\qquad + h_y \left(s,\Theta^m_s,m_s, u_s \right)^\top  \de Y^\epsilon_s +\sum_{j=1}^n h_{z^j}\left(s,\Theta^m_s,m_s, u_s \right)^\top \de Z^{\epsilon,j}_s  \bigg] ds. \label{lem:dJ_2-2}
\end{align}
Plugging \eqref{lem:dJ_2-2} with \eqref{lem:dJ_2-1}, and using the terminal conditions for $P^m_T$ and $\de Y^\epsilon_T$ and the initial condition for $R^m_0$, we obtain that 
\begin{align}
    &\e\bigg[\Phi_x\left(X^m_T, \lr\left(X^m_T\right) \right)^\top \de X^\epsilon_T  + \varphi_y \left(Y^m_0\right)^\top \de Y^\epsilon_0 \bigg] \notag \\
    =\ & \e \int_0^T \bigg[ b_2(s)^\top P^m_s+ \sum_{j=1}^n \sigma^j_2(s)^\top Q^{m,j}_s -f_4(s)^\top R^m_s \bigg]^\top \de v_s ds \notag \\
    &-\e\int_0^T \bigg[ h_x\left(s,\Theta^m_s,m_s, u_s\right)^\top \de X^\epsilon_s + h_y \left(s,\Theta^m_s,m_s, u_s \right)^\top \de Y^\epsilon_s \notag \\
    &\qquad\qquad +\sum_{j=1}^n h_{z^j}\left(s,\Theta^m_s,m_s, u_s \right)^\top \de Z^{\epsilon,j}_s \bigg] ds. \label{lem:dJ_2-4}
\end{align}
Combining \eqref{lem:dJ_1} and \eqref{lem:dJ_2-4}, we obtain 
\begin{align}
    &\frac{d}{d\epsilon}J(u+\epsilon\de v|m)\bigg|_{\epsilon=0} \notag \\
    =\ & \e\int_0^T \left[ b_2(s)^\top P^m_s+ \sigma_2(s)^\top Q^m_s -f_4(s)^\top R^m_s + h_v\left(s,\Theta^m_s,m_s,u_s\right) \right]^\top \de v_s ds. \label{lem:dJ_0}
\end{align}
Since $(m,u)$ is a solution for the MFG, we know that $u$ is an optimal control for Problem $\left(\mathbf{P}^{m}\right)$. As a direct consequence of \eqref{lem:dJ_0}, we obtain \eqref{thm:P1_2}. 
\endproof

The controlled state FBSDEs \eqref{FBSDE^v}, the corresponding adjoint FBSDEs \eqref{thm:P1_1}, the optimality condition \eqref{thm:P1_2} and the consistent condition \eqref{consistent_condition} constitute the following coupled system:
\begin{equation}\label{FBSDE:MFTC}
    \left\{
        \begin{aligned}
            &X_s= \xi+\int_0^s b \left(r,X_r, \lr\left(X_r\right), u_r \right)dr + \int_0^s \sigma\left(r,X_r, \lr\left(X_r\right), u_r \right)dB_r,\\
            &Y_s= g\left(X_T, \lr\left(X_T\right) \right) + \int_s^T f\left(r,\Theta_r,\lr\left(\Theta_r\right), u_r \right)dr -\int_s^T Z_r dB_r,\\
            &P_s= - g_1^\top  R_T  +\Phi_x\left(X_T, \lr\left(X_T\right) \right) + \int_s^T L_x\left(r,\pi_r, \lr\left(\Theta_r\right), u_r\right) dr -\int_s^T Q_r dB_r, \\
            &R_s= -\varphi_y \left(Y_0\right) -\int_0^s L_y \left(r,\pi_r, \lr\left(\Theta_r\right), u_r\right)dr -\sum_{j=1}^n \int_0^s L_{z^j}\left(r,\pi_r, \lr\left(\Theta_r\right), u_r \right)dB^j_r,\\
            &b_2(s)^\top P_s+ \sum_{j=1}^n \sigma^j_2(s)^\top Q^j_s -f_4(s)^\top R_s + h_v\left(s,\Theta_s,\lr\left(\Theta_s\right), u_s\right) =0,\quad s\in[0,T],
        \end{aligned}
    \right.
\end{equation}
where $\Theta_r:=\left(X_r,Y_r,Z_r\right)$ and $\pi_r:= \left(\Theta_r, P_r,Q_r,R_r\right)$. This system generalizes the forward-backward systems arising from the maximum principle in standard MFGs; see \cite[Equations (2.3)\&(2.4)]{AB11} for instance. We next prove the sufficient part of the maximum principle for our MFG \eqref{cost^v}–\eqref{consistent_condition} (i.e., Theorem~\ref{thm:P1} (2)) under the additional convexity Assumption \ref{assump:cost}-(ii). \\

\textit{Proof of Theorem~\ref{thm:P1} (2):} 
Suppose that System \eqref{FBSDE:MFTC} has a unique solution 
\begin{align*}
    (X,Y,Z,P,Q,R,u)\in \left(\sr_\f^2\times\sr_\f^2\times\lr_\f^2\times\sr_\f^2\times\lr_\f^2\times\sr_\f^2\times\lr_\f^2\right)(0,T),
\end{align*}
and we let 
\begin{align}\label{thm:suff_0-}
    m_s:=\lr\left(X_s,Y_s,Z_s\right),\quad \mu_s:=\lr\left(X_s\right), \quad 0\le s\le T. 
\end{align}
For any control $v\in\lr_\f^2(0,T)$ for Problem $\left(\mathbf{P}^{m}\right)$, we denote by $\left(X^{m,v},Y^{m,v},Z^{m,v}\right)$ the associated state processes and denote by $\de X_s:=X^{m,v}_s-X_s$, $\de Y_s:=Y^{m,v}_s-Y_s$ and $\de Z_s:=Z^{m,v}_s-Z_s$. From \eqref{cost^v} and the convexity conditions in Assumption \ref{assump:cost}-(ii), we know that 
\begin{align}
    &J(v|m)-J(u|m) \notag \\
    \geq\ & \e\bigg\{\int_0^T \bigg[ h_x\left(s,\Theta_s,m_s,u_s\right)^\top \de X_s+h_y\left(s,\Theta_s,m_s,u_s\right)^\top \de Y_s +\sum_{j=1}^n h_{z^j}\left(s,\Theta_s,m_s,u_s\right)^\top \de Z^j_s \notag\\
    &\quad\qquad  +h_v\left(s,\Theta_s,m_s,u_s\right)^\top \de v_s + \lambda |v_s-u_s|^2\bigg] ds  +\Phi_x \left(X_T,\mu_T\right)^\top \de X_s + \varphi_y \left(Y_0\right)^\top \de Y_0  \bigg\}. \label{thm:suff_1}
\end{align}
Similar as the approaches in \eqref{lem:dJ_2-1}-\eqref{lem:dJ_2-4}, we apply It\^o's formula for $P_s^\top \de X^\epsilon_s$ and $\de Y_s^\top R_s$ and take expectation, and then by use the terminal conditions for $P_T$ and $\de Y_T$ and also the initial condition for $R_0$, we have 
\begin{align}
    &\e\Bigg\{\int_0^T \bigg[ h_x\left(s,\Theta_s, m_s, u_s\right)^\top \de X^\epsilon_s + h_y \left(s,\Theta_s,m_s, u_s \right)^\top \de Y^\epsilon_s \notag\\
    &\qquad\qquad +\sum_{j=1}^n h_{z^j}\left(s,\Theta_s,m_s, u_s \right)^\top \de Z^{\epsilon,j}_s \bigg] ds  + \varphi_y \left(Y_0\right)^\top \de Y^\epsilon_0  + \Phi_x\left(X_T, \mu_T \right)^\top \de X^\epsilon_T   \bigg\} \notag \\
    =\ & \e \int_0^T \bigg[ b_2(s)^\top P_s+ \sum_{j=1}^n \sigma^j_2(s)^\top Q^j_s -f_4(s)^\top R_s \bigg]^\top \de v_s ds. \label{thm:suff_4}
\end{align}
From \eqref{thm:suff_1}, \eqref{thm:suff_4} and the optimality condition in \eqref{FBSDE:MFTC}, 
\begin{align*}
    J(v|m)-J(u|m) \geq \lambda \int_0^T \left\|v_s-u_s\right\|_2^2 ds.
\end{align*}
This shows that $u$ is the unique optimal control for Problem $\left(\mathbf{P}^{m}\right)$, and from \eqref{thm:suff_0-}, we know that $(m,u)$ is a solution of MFG defined in \eqref{cost^v}-\eqref{consistent_condition}. 

Suppose that $(m',u')$ is another solution for MFG. We denote by $\left(X',Y',Z'\right)$ the associated state processes and by $\left(P',Q',R'\right)$ the corresponding adjoint processes. From the consistent condition for $m'$, we know that 
\begin{align}\label{thm:suff_5}
    m'_s=\lr\left(X'_s,Y'_s,Z'_s\right),\qquad s\in[0,T];
\end{align}
and from Theorem~\ref{thm:P1} (1), we know that the following condition holds:
\begin{equation}\label{thm:suff_6}
    L_v\left(s,X'_s,Y'_s,Z'_s,m'_s,u'_s,P'_s,Q'_s,R'_s\right)=0,\quad  s\in[0,T],\ a.e., \quad \mathbb{P}-a.s..
\end{equation}
Then, the FBSDEs for $\left(X',Y',Z'\right)$, the FBSDEs for $\left(P',Q',R'\right)$, the Conditions \eqref{thm:suff_5} and \eqref{thm:suff_6} altogether show that the processes $(X,Y,Z,P,Q,R)$ also satisfy System for \eqref{FBSDE:MFTC}. Then, from the uniqueness of the solution to System \eqref{FBSDE:MFTC}, we have $(m',u')=(m,u)$, which shows that $(m,u)$ is the unique solution of MFG defined in \eqref{cost^v}-\eqref{consistent_condition}. 
\endproof

\section{Solvability of Problem~\ref{P2}}\label{sec:well-posedness}

In this section, we aim to establish the well-posedness of System \eqref{FBSDE:MFTC} under Assumptions~\ref{assump:linear} and \ref{assump:monoto}. Let $\mathbb{X}$ denote the space of processes 
\begin{align*}
    \Pi_s:=(\pi_s,u_s):= \left(\Theta_s,P_s,Q_s,R_s,u_s\right):= \left(X_s,Y_s,Z_s,P_s,Q_s,R_s,u_s\right),\  s\in[0,T],
\end{align*}
endowed with the norm
\begin{equation*}
	\begin{split}
		\|\Pi\|_{\mathbb{X}}^2:=\e\bigg[&\sup_{0\le s\le T}|X_s|^2 + \sup_{0\le s\le T}|Y_s|^2 + \sup_{0\le s\le T}|P_s|^2 + \sup_{0\le s\le T}|R_s|^2 \\
        &+\int_0^T \left(|Z_s|^2+|Q_s|^2+|u_s|^2\right)ds\bigg]<\infty.
	\end{split}
\end{equation*}
Our strategy is to prove that well-posedness of \eqref{FBSDE:MFTC} is preserved under small perturbations of the coefficients. To this end, we introduce an input
\begin{align*}
    \jr=\left(\jr^b,\jr^\sigma,\jr^f,\jr^g,\jr^x,\jr^y,\jr^z,\jr^\Phi,\jr^\varphi\right)\in \left(\lr^2_\f(0,T)\right)^3\times L^2_{\f_T}\times \left(\lr^2_\f(0,T)\right)^3 \times L^2_{\f_T}\times L^2_{\f_0}
\end{align*}
for System \eqref{FBSDE:MFTC}, and denote by $\mathbb{J}$ the space of all such inputs, equipped with the norm
\begin{equation*}
	\begin{split}
		\|\jr\|_{\mathbb{J}}^2:=\e\bigg[&\left|\jr^g\right|^2 + \left|\jr^\Phi\right|^2 + \left|\jr^\varphi\right|^2 +\int_0^T\left(\left|\jr^b_s\right|^2+\left|\jr^\sigma_s\right|^2 + \left|\jr^f_s\right|^2 + \left|\jr^x_s\right|^2 + \left|\jr^y_s\right|^2 + \left|\jr^z_s\right|^2\right)ds\bigg]<\infty.
	\end{split}
\end{equation*}
For any $(\gamma,\xi,\jr)\in [0,1]\times L_{\f_0}^2\times\mathbb{J}$, let $\Gamma(\gamma,\xi,\jr)$ denote the following forward–backward system:
\begin{equation}\label{FBSDE:MFTC=gamma}
    \left\{
        \begin{aligned}
            &X_s= \xi+\int_0^s \left[\gamma b \left(r,X_r, \lr\left(X_r\right), u_r \right) + \jr^b_r\right] dr + \int_0^s \left[\gamma\sigma\left(r,X_r, \lr\left(X_r\right), u_r \right) + \jr^\sigma_r\right] dB_r,\\
            &Y_s= \gamma g\left(X_T, \lr\left(X_T\right) \right) +\jr^g + \int_s^T \left[\gamma f\left(r,\Theta_r,\lr({ \Theta_r}), u_r \right) + \jr^f_r\right]dr -\int_s^T Z_r dB_r,\\
            &P_s= \gamma\left[- g_1^\top  R_T +\Phi_x\left(X_T, \lr\left(X_T\right) \right) \right] + \jr^\Phi  \\
            &\quad\qquad + \int_s^T \bigg[\gamma L_x\left(r,\pi_r,\lr(\Theta_r),u_r\right)  +  + \jr^x_r \bigg] dr -\int_s^T Q_r dB_r, \\
            &R_s= -\gamma \varphi_y \left(Y_0\right) - \jr^\varphi -\int_0^s \left[\gamma L_y \left(r,\pi_r,\lr(\Theta_r),u_r\right)  +\jr^y_r\right] dr \\
            &\quad\qquad -\sum_{j=1}^n \int_0^s \left[ \gamma L_{z^j}\left(r,\pi_r,\lr(\Theta_r),u_r\right)  + \jr^{z^j}_r\right] dB^j_r,\\
            &b_2(s)^\top P_s+ \sum_{j=1}^n \sigma^j_2(s)^\top Q^j_s -f_4(s)^\top R_s + h_v\left(s,\Theta_s,\lr({ \Theta_s}),u_s\right) =0,\quad s\in[0,T].
        \end{aligned}
    \right.
\end{equation}
Note that $\Gamma(1,\xi,0)$ is precisely System \eqref{FBSDE:MFTC}. For $\gamma\in[0,1]$, we say that Property $\left(\mathcal{Q}_\gamma\right)$ holds if, for any $(\xi,\jr)\in L^2_{\f_0}\times\mathbb{J}$, the system $\Gamma(\gamma,\xi,\jr)$ admits a unique solution in $\mathbb{X}$. Observe that $\left(\mathcal{Q}_0\right)$ holds trivially; when $\gamma=0$, there is no coupling in the system, so the processes $\pi$ are directly determined by $\jr$, and $u$ is then obtained from $\pi$ via the last equation in \eqref{FBSDE:MFTC=gamma} under the strong convexity of $h$ in $v$. Our goal is to prove that $\left(\mathcal{Q}_1\right)$ holds. To this end, we first establish the following estimate.

\begin{lemma}\label{lem:estimate}
    Under Assumptions~\ref{assump:linear} and \ref{assump:monoto}, suppose that $\left(\mathcal{Q}_\gamma\right)$ holds for some $\gamma\in[0,1)$. Then there exists $\delta(L,T)>0$, depending only on $(L,T)$, such that, whenever Condition \eqref{thm:P2_1} is satisfied, the corresponding solutions $\Pi^1,\Pi^2\in\mathbb{X}$ of $\Gamma\left(\gamma,\xi^1,\jr^1\right)$ and $\Gamma\left(\gamma,\xi^2,\jr^2\right)$ satisfy
    \begin{align}\label{lem:estimate_0}
        \left\|\Pi^2-\Pi^1\right\|^2_{\mathbb{X}}\le C\left(L,T,\lambda,\lambda_0,l,l_0,L_m\right)  \left(\left\|\xi^2-\xi^1\right\|_2^2 + \left\|\jr^2-\jr^1\right\|^2_{\mathbb{J}}\right).
    \end{align}
\end{lemma}

\begin{proof}
Set $\de\xi:=\xi^2-\xi^1$, $\de \jr:=\jr^2-\jr^1$ and $\de \Pi:= \left(\Pi^2-\Pi^1\right)$. From the FBSDEs satisfied by $\Pi^1$ and $\Pi^2$, the processes $\de \Pi$ solve
\begin{align}
    &\de X_s= \de \xi+\int_0^s \left\{\gamma \left[ b_0\left(r,\cdot\right)|^{\lr\left(X^2_r\right)}_{\lr\left(X^1_r\right)} +b_1(r)\de X_r +b_2(r)\de u_r\right] + \de \jr^b_r \right\} dr \notag \\
    &\qquad\qquad + \int_0^s \left\{\gamma \left[\sigma_0\left(r,\cdot\right)|^{\lr\left(X^2_r\right)}_{\lr\left(X^1_r\right)} + \sigma_1(r)\de X_r +\sigma_2(r)\de u_r\right] + \de \jr^\sigma_r\right\} dB_r, \notag \\
    &\de Y_s= -\int_s^T \de Z_r dB_r + \gamma g_0\left(\cdot\right)|^{\lr\left(X^2_T\right)}_{\lr\left(X^1_T\right)}+ \gamma g_1\de X_T +\de\jr^g \notag \\
    &\qquad\qquad + \int_s^T \bigg\{\gamma \bigg[ f_0\left(r,\cdot\right)|^{\lr\left(\Theta^2_r\right)}_{\lr\left(\Theta^1_r\right)} + f_1(r)\de X_r+ f_2(r)\de Y_r +\sum_{j=1}^n f^j_3(r) \de Z^j_r + f_4(r)\de u_r  \bigg] + \de \jr^f_r\bigg\}dr, \notag \\
    &\de P_s=  -\int_s^T \de Q_r dB_r + \gamma\bigg[ - g_1^\top  \de R_T   +\Phi_x\left(X^2_T, \lr\left(X^2_T\right) \right) - \Phi_x\left(X^1_T, \lr\left(X^1_T\right) \right) \bigg] + \de \jr^\Phi  \notag \\
    &\quad\qquad + \int_s^T \bigg\{\gamma \bigg[ b_1(r)^\top \de P_r + \sum_{j=1}^n \sigma^j_1(r)\de Q^j_r - f_1(r)^\top \de R_r  + h_x\left(r,\cdot\right)\big|^{\left(\Theta^2_r,\lr({ \Theta^2_r}),u^2_r\right)}_{\left(\Theta^1_r,\lr({ \Theta^1_r}),u^1_r\right)} \bigg]  + \de \jr^x_r \bigg\} dr, \notag \\
    &\de R_s= -\gamma \left[\varphi_y \left(Y^2_0\right)-\varphi_y \left(Y^1_0\right)\right] - \de \jr^\varphi +\int_0^s \bigg\{\gamma \bigg[f_2(r)^\top \de R_r  -h_y \left(r,\cdot\right)\big|^{\left(\Theta^2_r,\lr({ \Theta^2_r}),u^2_r\right)}_{\left(\Theta^1_r,\lr({\Theta^1_r}),u^1_r\right)} \bigg] +\de \jr^y_r\bigg\} dr \notag \\
    &\qquad\qquad +\sum_{j=1}^n \int_0^s \bigg\{\gamma \bigg[f^j_3(r)^\top \de R_r -h_{z^j}\left(r,\cdot\right)\big|^{\left(\Theta^2_r,\lr({ \Theta^2_r}),u^2_r\right)}_{\left(\Theta^1_r,\lr({ \Theta^1_r}),u^1_r\right)} \bigg] + \de \jr^{z^j}_r\bigg\} dB^j_r, \notag \\
    &b_2(s)^\top \de P_s+ \sum_{j=1}^n \sigma^j_2(s)^\top \de Q^j_s -f_4(s)^\top \de R_s + h_v\left(s,\cdot\right)\big|^{\left(\Theta^2_s,\lr\left({\Theta^2_s}\right),u^2_s\right)}_{\left(\Theta^1_s,\lr\left({\Theta^1_s}\right),u^1_s\right)} =0,\quad s\in[0,T]. \label{lem:estimate_FBSDE}
\end{align}
Applying It\^o's formula to $\de P_s^\top \de X_s$ and taking expectations yields
\begin{align}
    &\e\left[\de P_T^\top \de X_T -\de P_t^\top \de\xi\right] \notag\\
    =\ & \e\int_0^T \bigg\{ \gamma \de P_s^\top  b_0\left(s,\cdot\right)|^{\lr\left(X^2_s\right)}_{\lr\left(X^1_s\right)} +\gamma \sum_{j=1}^n \left(\de Q^j_s\right)^\top  \sigma^j_0\left(s,\cdot\right)|^{\lr\left(X^2_s\right)}_{\lr\left(X^1_s\right)} \notag \\
    &\quad\qquad + \gamma \de u_s^\top \bigg[b_2(s)^\top \de P_s  + \sum_{j=1}^n \sigma^j_2(s)^\top \de Q^j_s\bigg] + \gamma \de R_s^\top  f_1(s) \de X_s   \notag \\
    &\quad\qquad - \gamma \left[h_x\left(s,\cdot\right)\big|^{\left(\Theta^2_s,\lr\left({ \Theta^2_s}\right),u^2_s\right)}_{\left(\Theta^1_s,\lr\left({ \Theta^1_s}\right),u^1_s\right)}\right]^\top \de X_s + \de P_s^\top\de \jr^b_s  +  \sum_{j=1}^n \left(\de Q^j_s\right)^\top \de \jr^{\sigma^j}_s - \de X_s^\top \de \jr^x_s  \bigg\} ds. \label{lem:estimate_1}
\end{align}
Similarly, applying It\^o's formula to $\de R_s^\top \de Y_s$ gives
\begin{align}
    &\e\left[\de R_T^\top \de Y_T -\de R_t^\top \de Y_t \right] \notag \\
    =\ & \e\int_0^T \bigg\{-\gamma \de R_s^\top  f_0\left(s,\cdot\right)|^{\lr\left(\Theta^2_s\right)}_{\lr\left(\Theta^1_s\right)} -\gamma \de R_s^\top f_1(s)\de X_s -\gamma \de u_s^\top f_4(s)\de R_s \notag\\
    &\quad\qquad  - \gamma \left[h_y \left(s,\cdot\right)\big|^{\left(\Theta^2_s,\lr\left({ \Theta^2_s}\right),u^2_s\right)}_{\left(\Theta^1_s,\lr\left({ \Theta^1_s}\right),u^1_s\right)}\right]^\top \de Y_s  -\gamma \sum_{j=1}^n   \left[h_{z^j}\left(s,\cdot\right)\big|^{\left(\Theta^2_s,\lr\left({ \Theta^2_s}\right),u^2_s\right)}_{\left(\Theta^1_s,\lr\left({ \Theta^1_s}\right),u^1_s\right)} \right]^\top \de Z^j_s \notag\\
    &\quad\qquad -\de R_s^\top \de \jr^f_s + \de Y_s^\top \de \jr^y_s  +\sum_{j=1}^n \left(\de Z^j_s\right)^\top \de \jr^{z^j}_s  \bigg\} ds. \label{lem:estimate_2}
\end{align}
Combining \eqref{lem:estimate_1} and \eqref{lem:estimate_2} and using the last equality in \eqref{lem:estimate_FBSDE}, we know that
\begin{align}
    &\e\left[\de P_T^\top \de X_T + \de R_T^\top \de Y_T -\de P_0^\top \de\xi -\de R_0^\top \de Y_0 \right] \notag\\
    =\ & \e\int_0^T \bigg\{ \gamma \de P_s^\top  b_0\left(s,\cdot\right)|^{\lr\left(X^2_s\right)}_{\lr\left(X^1_s\right)} + \gamma \sum_{j=1}^{n} \left(\de Q^j_s\right)^\top  \sigma^j_0\left(s,\cdot\right)|^{\lr\left(X^2_s\right)}_{\lr\left(X^1_s\right)} -\gamma \de R_s^\top  f_0\left(s,\cdot\right)|^{\lr\left(\Theta^2_s\right)}_{\lr\left(\Theta^1_s\right)} \notag \\
    &\quad\qquad + \gamma \de u_s^\top \bigg[b_2(s)^\top \de P_s  + \sum_{j=1}^n \sigma^j_2(s)^\top \de Q^j_s - f_4(s)\de R_s \bigg]  \notag \\
    &\quad\qquad - \gamma \left[h_x\left(s,\cdot\right)\big|^{\left(\Theta^2_s,\lr\left({ \Theta^2_s}\right),u^2_s\right)}_{\left(\Theta^1_s,\lr\left({ \Theta^1_s}\right),u^1_s\right)}\right]^\top \de X_s  - \gamma \left[h_y \left(s,\cdot\right)\big|^{\left(\Theta^2_s,\lr\left({ \Theta^2_s}\right),u^2_s\right)}_{\left(\Theta^1_s,\lr\left({ \Theta^1_s}\right),u^1_s\right)}\right]^\top \de Y_s  \notag \\
    &\quad\qquad -\gamma \sum_{j=1}^n   \left[h_{z^j}\left(s,\cdot\right)\big|^{\left(\Theta^2_s,\lr\left({ \Theta^2_s}\right),u^2_s\right)}_{\left(\Theta^1_s,\lr\left({ \Theta^1_s}\right),u^1_s\right)} \right]^\top \de Z^j_s + \de P_s^\top\de \jr^b_s  +  \sum_{j=1}^n \left(\de Q^j_s\right)^\top \de \jr^{\sigma^j}_s  \notag\\
    &\quad\qquad - \de X_s^\top \de \jr^x_s -\de R_s^\top \de \jr^f_s + \de Y_s^\top \de \jr^y_s  +\sum_{j=1}^n \left(\de Z^j_s\right)^\top \de \jr^{z^j}_s  \bigg\} ds \notag \\
    =\ & \e\int_0^T \bigg\{ \gamma \de P_s^\top  b_0\left(s,\cdot\right)|^{\lr\left(X^2_s\right)}_{\lr\left(X^1_s\right)} + \gamma \sum_{j=1}^{n} \left(\de Q^j_s\right)^\top  \sigma^j_0\left(s,\cdot\right)|^{\lr\left(X^2_s\right)}_{\lr\left(X^1_s\right)} -\gamma \de R_s^\top  f_0\left(s,\cdot\right)|^{\lr\left(\Theta^2_s\right)}_{\lr\left(\Theta^1_s\right)} \notag\\
    &\quad\qquad - \gamma \left[h_v\left(s,\cdot\right)\big|^{\left(\Theta^2_s,\lr\left({\Theta^2_s}\right),u^2_s\right)}_{\left(\Theta^1_s,\lr\left({\Theta^1_s}\right),u^1_s\right)} \right]^\top \de u_s - \gamma \left[h_x\left(s,\cdot\right)\big|^{\left(\Theta^2_s,\lr\left({ \Theta^2_s}\right),u^2_s\right)}_{\left(\Theta^1_s,\lr\left({ \Theta^1_s}\right),u^1_s\right)}\right]^\top \de X_s  \notag\\
    &\quad\qquad - \gamma \left[h_y \left(s,\cdot\right)\big|^{\left(\Theta^2_s,\lr\left({ \Theta^2_s}\right),u^2_s\right)}_{\left(\Theta^1_s,\lr\left({ \Theta^1_s}\right),u^1_s\right)}\right]^\top \de Y_s  -\gamma \sum_{j=1}^n   \left[h_{z^j}\left(s,\cdot\right)\big|^{\left(\Theta^2_s,\lr\left({ \Theta^2_s}\right),u^2_s\right)}_{\left(\Theta^1_s,\lr\left({ \Theta^1_s}\right),u^1_s\right)} \right]^\top \de Z^j_s + \de P_s^\top\de \jr^b_s   \notag\\
    &\quad\qquad +  \sum_{j=1}^n \left(\de Q^j_s\right)^\top \de \jr^{\sigma^j}_s  - \de X_s^\top \de \jr^x_s -\de R_s^\top \de \jr^f_s + \de Y_s^\top \de \jr^y_s  +\sum_{j=1}^n \left(\de Z^j_s\right)^\top \de \jr^{z^j}_s  \bigg\} ds. \label{lem:estimate_3-}
\end{align}
The monotonicity and convexity conditions of $h$ in Assumption \ref{assump:monoto} imply that 
\begin{align}
    & \e\int_0^T \bigg\{- \gamma \left[h_v\left(s,\cdot\right)\big|^{\left(\Theta^2_s,\lr\left({\Theta^2_s}\right),u^2_s\right)}_{\left(\Theta^1_s,\lr\left({\Theta^1_s}\right),u^1_s\right)} \right]^\top \de u_s - \gamma \left[h_x\left(s,\cdot\right)\big|^{\left(\Theta^2_s,\lr\left({ \Theta^2_s}\right),u^2_s\right)}_{\left(\Theta^1_s,\lr\left({ \Theta^1_s}\right),u^1_s\right)}\right]^\top \de X_s   \notag \\
    &\quad\qquad - \gamma \left[h_y \left(s,\cdot\right)\big|^{\left(\Theta^2_s,\lr\left({ \Theta^2_s}\right),u^2_s\right)}_{\left(\Theta^1_s,\lr\left({ \Theta^1_s}\right),u^1_s\right)}\right]^\top \de Y_s  -\gamma \sum_{j=1}^n   \left[h_{z^j}\left(s,\cdot\right)\big|^{\left(\Theta^2_s,\lr\left({ \Theta^2_s}\right),u^2_s\right)}_{\left(\Theta^1_s,\lr\left({ \Theta^1_s}\right),u^1_s\right)} \right]^\top \de Z^j_s   \bigg\} ds \notag \\
    =\ & -\gamma \e\int_0^T \bigg\{ \left[h^0_x\left(s,\cdot\right)\big|^{\left(\Theta^2_s,\lr\left({ \Theta^2_s}\right)\right)}_{\left(\Theta^1_s,\lr\left({ \Theta^1_s}\right)\right)}\right]^\top \de X_s + \left[h^0_y \left(s,\cdot\right)\big|^{\left(\Theta^2_s,\lr\left({ \Theta^2_s}\right)\right)}_{\left(\Theta^1_s,\lr\left({ \Theta^1_s}\right)\right)}\right]^\top \de Y_s   \notag \\
    &\quad\qquad\qquad + \sum_{j=1}^n   \left[h^0_{z^j}\left(s,\cdot\right)\big|^{\left(\Theta^2_s,\lr\left({ \Theta^2_s}\right)\right)}_{\left(\Theta^1_s,\lr\left({ \Theta^1_s}\right)\right)} \right]^\top \de Z^j_s   \bigg\} ds \notag \\
    &-\gamma \e\int_0^T \bigg\{ \left[h^1_v\left(s,\cdot\right)\big|^{\left(\Theta^2_s,\lr\left({\Theta^2_s}\right),u^2_s\right)}_{\left(\Theta^1_s,\lr\left({\Theta^1_s}\right),u^1_s\right)} \right]^\top \de u_s + \left[h^1_x\left(s,\cdot\right)\big|^{\left(\Theta^2_s,\lr\left({ \Theta^2_s}\right),u^2_s\right)}_{\left(\Theta^1_s,\lr\left({ \Theta^1_s}\right),u^1_s\right)}\right]^\top \de X_s   \notag \\
    &\quad\qquad\qquad  + \left[h^1_y \left(s,\cdot\right)\big|^{\left(\Theta^2_s,\lr\left({ \Theta^2_s}\right),u^2_s\right)}_{\left(\Theta^1_s,\lr\left({ \Theta^1_s}\right),u^1_s\right)}\right]^\top \de Y_s + \sum_{j=1}^n   \left[h^1_{z^j}\left(s,\cdot\right)\big|^{\left(\Theta^2_s,\lr\left({ \Theta^2_s}\right),u^2_s\right)}_{\left(\Theta^1_s,\lr\left({ \Theta^1_s}\right),u^1_s\right)} \right]^\top \de Z^j_s   \bigg\} ds \notag \\
    \le\ & -\gamma \e\int_0^T \bigg\{ \left[h^1_v\left(s,\cdot\right)\big|^{\left(\Theta^2_s,\lr\left({\Theta^2_s}\right),u^2_s\right)}_{\left(\Theta^1_s,\lr\left({\Theta^1_s}\right),u^1_s\right)} \right]^\top \de u_s + \left[h^1_x\left(s,\cdot\right)\big|^{\left(\Theta^2_s,\lr\left({ \Theta^2_s}\right),u^2_s\right)}_{\left(\Theta^1_s,\lr\left({ \Theta^1_s}\right),u^1_s\right)}\right]^\top \de X_s   \notag \\
    &\quad\qquad\qquad  + \left[h^1_y \left(s,\cdot\right)\big|^{\left(\Theta^2_s,\lr\left({ \Theta^2_s}\right),u^2_s\right)}_{\left(\Theta^1_s,\lr\left({ \Theta^1_s}\right),u^1_s\right)}\right]^\top \de Y_s + \sum_{j=1}^n   \left[h^1_{z^j}\left(s,\cdot\right)\big|^{\left(\Theta^2_s,\lr\left({ \Theta^2_s}\right),u^2_s\right)}_{\left(\Theta^1_s,\lr\left({ \Theta^1_s}\right),u^1_s\right)} \right]^\top \de Z^j_s   \bigg\} ds \notag\\
    =\ & -\gamma \e\int_0^T \bigg\{ \left[h^1_v\left(s,\cdot,\lr\left({\Theta^2_s}\right),\cdot\right)\big|^{\left(\Theta^2_s,u^2_s\right)}_{\left(\Theta^1_s,u^1_s\right)} \right]^\top \de u_s + \left[h^1_x\left(s,\cdot,\lr\left({\Theta^2_s}\right),\cdot \right)\big|^{\left(\Theta^2_s,u^2_s\right)}_{\left(\Theta^1_s,u^1_s\right)}\right]^\top \de X_s   \notag \\
    &\quad\qquad\qquad  + \left[h^1_y \left(s,\cdot,\lr\left({\Theta^2_s}\right),\cdot\right)\big|^{\left(\Theta^2_s,u^2_s\right)}_{\left(\Theta^1_s,u^1_s\right)}\right]^\top \de Y_s + \sum_{j=1}^n   \left[h^1_{z^j}\left(s,\cdot,\lr\left({\Theta^2_s}\right),\cdot\right)\big|^{\left(\Theta^2_s,u^2_s\right)}_{\left(\Theta^1_s,u^1_s\right)} \right]^\top \de Z^j_s   \bigg\} ds \notag\\
    &-\gamma \e\int_0^T \bigg\{ \left[h^1_v\left(s,\Theta^1_s,\cdot,u^1_s\right)\big|^{\lr\left({\Theta^2_s}\right)}_{\lr\left({\Theta^1_s}\right)} \right]^\top \de u_s + \left[h^1_x\left(s,\Theta^1_s,\cdot,u^1_s\right)\big|^{\lr\left({\Theta^2_s}\right)}_{\lr\left({\Theta^1_s}\right)}\right]^\top \de X_s   \notag \\
    &\quad\qquad\qquad  + \left[h^1_y \left(s,\Theta^1_s,\cdot,u^1_s\right)\big|^{\lr\left({\Theta^2_s}\right)}_{\lr\left({\Theta^1_s}\right)}\right]^\top \de Y_s + \sum_{j=1}^n   \left[h^1_{z^j}\left(s,\Theta^1_s,\cdot,u^1_s\right)\big|^{\lr\left({\Theta^2_s}\right)}_{\lr\left({\Theta^1_s}\right)} \right]^\top \de Z^j_s   \bigg\} ds \notag\\
    \le\ & -2 \gamma \int_0^T \left(\lambda_0 \left\|\de \Theta_s \right\|_2^2+\lambda\left\|\de u_s\right\|_2^2  \right) ds + \gamma \int_0^T \left(l \|\de\Theta_s\|_2\cdot \|\de u_s\|_2 + l_0 \sqrt{n+2} \|\de\Theta_s\|^2_2 \right)   ds. \label{lem:estimate_3}
\end{align}
From the $L_m$-Lipschitz continuity of $b_0$ and $\sigma_0$ in $\mu$ and $f_0$ in $m$ as stated in Assumption~\ref{assump:linear}, we have 
\begin{align}
    &\bigg|\e\int_0^T \bigg[ \gamma \de P_s^\top  b_0\left(s,\cdot\right)|^{\lr\left(X^2_s\right)}_{\lr\left(X^1_s\right)} + \gamma \sum_{j=1}^{n} \left(\de Q^j_s\right)^\top  \sigma^j_0\left(s,\cdot\right)|^{\lr\left(X^2_s\right)}_{\lr\left(X^1_s\right)} - \gamma \de R_s^\top  f_0\left(s,\cdot\right)|^{\lr\left(\Theta^2_s\right)}_{\lr\left(\Theta^1_s\right)} \bigg] ds \bigg| \notag \\
    \le\ & L_m \gamma\  \e\int_0^T \bigg[ \bigg(|\de P_s|+\sum_{j=1}^{n} \left|\de Q^j_s\right| \bigg)\cdot W_2\left(\lr\left(X^2_s\right),\lr\left(X^1_s\right) \right)  + |\de R_s| \cdot \left\|\de \Theta_s \right\|_2 \bigg] ds \notag\\
    \le\ &  L_m \gamma\  \int_0^T \left( \sqrt{n+2} \left\|\left(\de P_s,\de Q_s,\de R_s\right)\right\|_2  \cdot \left\|\de X_s\right\|_2 +  \left\|\left(\de X_s,\de Y_s,\de Z_s\right)\right\|_2  \cdot \left\|\de R_s\right\|_2 \right) ds. \label{lem:estimate_3'}
\end{align}
Substituting \eqref{lem:estimate_3} and \eqref{lem:estimate_3'} into \eqref{lem:estimate_3-} yields
\begin{align}
    &\e\left[\de P_T^\top \de X_T + \de R_T^\top \de Y_T -\de P_0^\top \de\xi -\de R_0^\top \de Y_0 \right] \notag\\
    \le\ & - \gamma \int_0^T \left[ \left(2\lambda_0 - l_0 \sqrt{n+2} \right) \left\|\de \Theta_s \right\|_2^2 - l \|\de\Theta_s\|_2\cdot \|\de u_s\|_2  +2\lambda\left\|\de u_s\right\|_2^2   \right]ds   \notag \\
    & + L_m \gamma\  \int_0^T  \left( \sqrt{n+2} \left\|\left(\de P_s,\de Q_s,\de R_s\right)\right\|_2  \cdot \left\|\de X_s\right\|_2 +  \left\|\left(\de X_s,\de Y_s,\de Z_s\right)\right\|_2  \cdot \left\|\de R_s\right\|_2 \right) ds \notag\\
    & +C \|\de \jr\|_{\mathbb{J}} \cdot  \left(\int_0^T  \|\de \pi_s\|^2_2    ds\right)^{\frac{1}{2}} . \label{lem:estimate_3+}
\end{align}
On the other hand, by using the terminal conditions for $\de P_T$ and $\de Y_T$, the initial condition for $\de R_0$, and Assumption~\ref{assump:monoto} on $\varphi$ and $\Phi$, we get
\begin{align}
    &\e\left[\de P_T^\top \de X_T + \de R_T^\top \de Y_T -\de P_0^\top \de\xi -\de R_0^\top \de Y_0 \right] \notag \\
    =\ & \e\bigg\{ \gamma \de Y_0^\top \left[\varphi_y \left(Y^2_0\right)-\varphi_y \left(Y^1_0\right)\right]+ \gamma \left[\Phi^0_x\left(X^2_T, \lr\left(X^2_T\right) \right) - \Phi^0_x\left(X^1_T, \lr\left(X^1_T\right) \right)\right]^\top \de X_T \notag \\
    &\quad + \gamma \left[\Phi^1_x\left(\cdot, \lr\left(X^2_T\right) \right)\big|^{X^2_T}_{X^1_T} \right]^\top \de X_T + \gamma \left[\Phi^1_x\left(X^1_T, \cdot\right)\big|^{\lr\left(X^2_T\right) }_{\lr\left(X^1_T\right) }\right]^\top \de X_T  \notag\\
    &\quad + \gamma \de R_T^\top\; g_0\left(\cdot\right)|^{\lr\left(X^2_T\right)}_{\lr\left(X^1_T\right)} + \de X_T^\top \de \jr^\Phi +  \de R_T^\top \de\jr^g + \de Y_0^\top \de \jr^\varphi -\de P_0^\top \de\xi  \bigg\} \notag\\
    \geq\ & \gamma \left(2\lambda_0 -l_0\right) \|\de X_T\|_2^2 - L_m\gamma\ \left\|\de R_T\right\|_2  \cdot \left\|\de X_T\right\|_2 \notag \\
    & - \|\de \jr\|_{\mathbb{J}}\cdot \left( \|\de X_T\|_2  +  \|\de R_T\|_2 + \|\de Y_0\|_2 \right) - \|\de\xi\|_2 \cdot \|\de P_0\|_2. \notag
\end{align}
Combining this with \eqref{lem:estimate_3+} gives
\begin{align}
    &\gamma \int_0^T \left[ \left(2\lambda_0 - l_0 \sqrt{n+2} \right) \left\|\de \Theta_s \right\|_2^2 - l \|\de\Theta_s\|_2\cdot \|\de u_s\|_2  +2\lambda\left\|\de u_s\right\|_2^2   \right]ds + \gamma \left(2\lambda_0 -l_0\right) \|\de X_T\|_2^2 \notag\\
    \le\ & L_m \gamma\  \int_0^T \left( \sqrt{n+2} \left\|\left(\de P_s,\de Q_s,\de R_s\right)\right\|_2  \cdot \left\|\de X_s\right\|_2 +  \left\|\left(\de X_s,\de Y_s,\de Z_s\right)\right\|_2  \cdot \left\|\de R_s\right\|_2 \right) ds \notag\\
    & + L_m\gamma\ \left\|\de R_T\right\|_2  \cdot \left\|\de X_T\right\|_2 \notag \\
    & +C \left(\|\de \jr\|_{\mathbb{J}} + \|\de\xi\|_2\right) \cdot \bigg[ \left(\int_0^T  \|\de \pi_s\|^2_2    ds\right)^{\frac{1}{2}} + \|\de X_T\|_2  +  \|\de R_T\|_2 + \|\de Y_0\|_2  +  \|\de P_0\|_2 \bigg]. \label{lem:estimate_4}
\end{align}
Standard estimate for the SDE of $\de X$ yields
\begin{align}
    \e\bigg[\sup_{0\le s\le T} \left|\de X_s\right|^2\bigg]\le C(L,T) \left[ \|\de\xi\|^2_2 + \gamma^2 \int_0^T  \left\|\de u_s\right\|_2^2 ds + \int_0^T \left(\left\|\de \jr^b_s\right\|_2^2 + \left\|\de \jr^\sigma_s\right\|_2^2 \right) ds \right]; \label{lem:estimate_5} 
\end{align}
then, by using standard estimate for the BSDE of $(\de Y,\de Z)$ and Estimate \eqref{lem:estimate_5} (and also the fact that $0\le \gamma\le 1$), we have
\begin{align}
    &\e\bigg[\sup_{0\le s\le T} \left|\de Y_s\right|^2+\int_0^T \left|\de Z_s\right|^2ds \bigg] \notag \\
    \le\ & C(L,T) \bigg[\gamma^2\sup_{0\le s\le T} \left\|\de X_s\right\|_2^2+\left\|\de\jr^g\right\|^2_2 +\gamma^2 \int_0^T  \left\|\de u_s\right\|_2^2 ds + \int_0^T \left\|\de \jr^f_s\right\|_2^2  ds \bigg]\notag\\
    \le\ & C(L,T) \bigg[\|\de\xi\|^2_2 +\left\|\de\jr^g\right\|^2_2 +\gamma^2 \int_0^T  \left\|\de u_s\right\|_2^2 ds + \int_0^T\left(\left\|\de \jr^b_s\right\|_2^2 + \left\|\de \jr^\sigma_s\right\|_2^2 + \left\|\de \jr^f_s\right\|_2^2 \right)  ds \bigg]. \label{lem:estimate_6} 
\end{align}
Similarly, standard estimates for the SDE of $\de R$ together with \eqref{lem:estimate_5} and \eqref{lem:estimate_6} give
\begin{align}
    \e\bigg[\sup_{0\le s\le T} \left|\de R_s\right|^2\bigg]\le\ & C(L,T) \bigg[ \gamma^2\sup_{0\le s\le T} \left\|\de Y_s\right\|^2_2 + \gamma^2 \int_0^T  \left(\left\|\de X_s\right\|_2^2 + \left\|\de Z_s\right\|_2^2 + \left\|\de u_s\right\|_2^2 \right)ds \notag \\
    &\qquad\qquad +\left\|\de\jr^\varphi\right\|_2^2 + \int_0^T \left(\left\|\de \jr^y_s\right\|_2^2 + \left\|\de \jr^z_s\right\|_2^2 \right) ds \bigg] \notag\\
    \le\ & C(L,T) \bigg[ \|\de\xi\|^2_2 +\left\|\de\jr^g\right\|^2_2 +\left\|\de\jr^\varphi\right\|_2^2 + \gamma^2 \int_0^T  \left\|\de u_s\right\|_2^2 ds \notag \\
    &\qquad\qquad + \int_0^T \left(\left\|\de \jr^b_s\right\|_2^2 + \left\|\de \jr^\sigma_s\right\|_2^2 + \left\|\de \jr^f_s\right\|_2^2 + \left\|\de \jr^y_s\right\|_2^2 + \left\|\de \jr^z_s\right\|_2^2 \right) ds \bigg]; \label{lem:estimate_7} 
\end{align}
and finally, the standard BSDE estimate for $(\de P,\de Q)$ combined with \eqref{lem:estimate_5}--\eqref{lem:estimate_7} yields
\begin{align}
    &\e\bigg[\sup_{0\le s\le T} \left|\de P_s\right|^2+\int_0^T \left|\de Q_s\right|^2ds \bigg] \notag \\
    \le\ & C(L,T) \bigg[\gamma^2\sup_{0\le s\le T} \left\|\de X_s\right\|_2^2+\gamma^2\sup_{0\le s\le T} \left\|\de R_s\right\|_2^2+\left\|\de\jr^\Phi\right\|^2_2 \notag \\
    &\qquad\qquad +\gamma^2 \int_0^T  \left(\left\|\de Y_s\right\|_2^2+\left\|\de Z_s\right\|_2^2+\left\|\de u_s\right\|_2^2\right) ds + \int_0^T \left\|\de \jr^x_s\right\|_2^2  ds \bigg]\notag\\
    \le\ & C(L,T) \bigg(\|\de\xi\|^2_2 +\left\|\de\jr\right\|^2_{\mathbb{J}}  +\gamma^2 \int_0^T  \left\|\de u_s\right\|_2^2 ds \bigg). \label{lem:estimate_8} 
\end{align}
Combining \eqref{lem:estimate_5}--\eqref{lem:estimate_8}, we have
\begin{align}
    \|(\de\pi,0)\|^2_{\mathbb{X}} \le C(L,T) \bigg(\|\de\xi\|^2_2 +\left\|\de\jr\right\|^2_{\mathbb{J}}  +\gamma^2 \int_0^T  \left\|\de u_s\right\|_2^2 ds \bigg), \label{lem:estimate_9} 
\end{align}
where $(\de\pi,0)$ denotes $\de\Pi$ with $\de u$ replaced by $0$, and belongs to $\mathbb{X}$. From \eqref{lem:estimate_4} and \eqref{lem:estimate_9}, it follows that
\begin{align*}
    &\gamma \int_0^T \left[ \left(2\lambda_0 - l_0 \sqrt{n+2} \right) \left\|\de \Theta_s \right\|_2^2 - l \|\de\Theta_s\|_2\cdot \|\de u_s\|_2  +\left(2\lambda - L_m  C(L,T) \right)\left\|\de u_s\right\|_2^2   \right]ds \\
    &+ \gamma \left(2\lambda_0 -l_0\right) \|\de X_T\|_2^2 \notag\\
    \le\ & C(L,T) \left(\|\de\xi\|_2 + \|\de \jr\|_{\mathbb{J}}\right) \cdot \gamma \left( \int_0^T  \left\|\de u_s\right\|_2^2 ds \right)^{\frac{1}{2}} +  C(L,T) \left(\|\de\xi\|^2_2 +\left\|\de\jr\right\|^2_{\mathbb{J}} \right). 
\end{align*}
In view of \eqref{assmp:condition} in Assumption~\ref{assump:monoto}, by choosing $\delta(L,T):= C(L,T)^{-1}$, whenever Condition \eqref{thm:P2_1} is satisfied, the above inequality implies
\begin{align*}
    &\gamma  \int_0^T \left\|\de u_s\right\|_2^2   ds \\
    \le\ & C\left(L,T,\lambda,\lambda_0,l,l_0,L_m\right)\bigg[ \left(\|\de\xi\|_2 + \|\de \jr\|_{\mathbb{J}}\right) \cdot \gamma \left( \int_0^T  \left\|\de u_s\right\|_2^2 ds \right)^{\frac{1}{2}} +   \left(\|\de\xi\|^2_2 +\left\|\de\jr\right\|^2_{\mathbb{J}} \right) \bigg], 
\end{align*}
and consequently
\begin{align*}
    \gamma  \int_0^T \left\|\de u_s\right\|_2^2   ds \le\ & C\left(L,T,\lambda,\lambda_0,l,l_0,L_m\right)  \left(\|\de\xi\|^2_2 +\left\|\de\jr\right\|^2_{\mathbb{J}} \right). 
\end{align*}
Substituting this back into \eqref{lem:estimate_9} gives
\begin{align}
    \|(\de\pi,0)\|^2_{\mathbb{X}} \le C\left(L,T,\lambda,\lambda_0,l,l_0,L_m\right)  \left(\|\de\xi\|^2_2 +\left\|\de\jr\right\|^2_{\mathbb{J}} \right). \label{lem:estimate_10} 
\end{align}
From the last equality in \eqref{lem:estimate_FBSDE}, together with the Lipschitz continuity of $h_v$ and the convexity of $h$ in $v$, we deduce
\begin{align*}
    0=\ & \de u_s^\top \bigg(b_2(s)^\top \de P_s+ \sum_{j=1}^n \sigma^j_2(s)^\top \de Q^j_s -f_4(s)^\top \de R_s + h_v(s,\cdot)\big|^{\left(\Theta^2_s,\lr\left({ \Theta^2_s}\right),u^2_s\right)}_{\left(\Theta^1_s,\lr\left({ \Theta^1_s}\right),u^1_s\right)} \bigg)\\
    =\ & \de u_s^\top \bigg(b_2(s)^\top \de P_s+ \sum_{j=1}^n \sigma^j_2(s)^\top \de Q^j_s - f_4(s)^\top \de R_s + h_v(s,\cdot,u_2)\big|^{\left(\Theta^2_s,\lr\left({ \Theta^2_s}\right)\right)}_{\left(\Theta^1_s,\lr\left({ \Theta^1_s}\right)\right)} \bigg)\\
    & + \Big(h_v\left(s,\Theta^1_s,\lr\left({ \Theta^1_s}\right),\cdot\right)\big|^{u^2_s}_{u^1_s} \Big)^\top \de u_s\\
    \geq \ & -C(L) \left| \de u_s\right|\cdot \bigg( \left|\de P_s\right| + \left|\de Q_s\right| + \left|\de R_s\right| + \left|\de \Theta_s\right| +\left\|{ \de \Theta_s}\right\|_2 \bigg) + 2\lambda \left|\de u_s\right|^2,
\end{align*}
which implies
\begin{align*}
    \left|\de u_s\right| \le C(L,\lambda) \bigg(\left|\de \Theta_s\right| +\left\|{ \de \Theta_s}\right\|_2 + \left|\de P_s\right| + \left|\de Q_s\right| + \left|\de R_s\right| \bigg). 
\end{align*}
By combining the last inequality and \eqref{lem:estimate_10}, we obtain \eqref{lem:estimate_0}.
\end{proof}

The following lemma plays a crucial role in the proof of our main result.

\begin{lemma}\label{lem:extend}
    Under Assumptions~\ref{assump:linear} and \ref{assump:monoto}, suppose that $\left(\mathcal{Q}_\gamma\right)$ holds for some $\gamma\in[0,1)$. Then, there exists $\delta(L,T)>0$ depending only on $(L,T)$, such that if Condition \eqref{thm:P2_1} is satisfied, then there exists a positive constant $\eta_0$ independent of $\gamma$ for which $\left(\mathcal{Q}_{\gamma+\eta}\right)$ holds for any $\eta\in [0, \eta_0 \wedge (1-\gamma )]$.
\end{lemma}

\begin{proof}
We show that for any $(\xi,\jr)\in L^2_{\f_0}\times\mathbb{J}$ and $\eta>0$, System $\Gamma(\gamma+\eta,\xi,\jr)$ admits a unique solution in $\mathbb{X}$. To this end, we define a map $\mathcal{M}:\mathbb{X}\to \mathbb{X}$ as follows. For any $\Pi=(X,Y,Z,P,Q,R,u)\in\mathbb{X}$, we set $\mathcal{M}(\Pi)$ to be the unique solution of System $\Gamma(\gamma,\xi,\jr')$, where the input $\jr'$ is defined as 
\begin{align*}
    &{\jr'_s}^b:= \eta b \left(s,X_s, \lr\left(X_s\right), u_s \right) + \jr^b_s,\qquad {\jr'_s}^\sigma:= \eta \sigma \left(s,X_s, \lr\left(X_s\right), u_s \right) + \jr^\sigma_s,\\
    &{\jr'_s}^f:= \eta f\left(s,\Theta_s,\lr({ \Theta_s}), u_s \right) + \jr^f_s,\qquad {\jr'}^g:= \eta g\left(X_T, \lr\left(X_T\right) \right) +\jr^g,\\
    &{\jr'}^\Phi:= \eta\left[ - g_1^\top  R_T +\Phi_x\left(X_T, \lr\left(X_T\right) \right) \right] + \jr^\Phi,\qquad {\jr'_s}^x:=\eta L_x\left(s,\pi_s,\lr(\Theta_s),u_s\right) + \jr^x_s,\\
    &{\jr'}^\varphi:= \eta \varphi_y \left(Y_0\right) + \jr^\varphi, \qquad {\jr'_s}^y:= \eta L_y \left(s,\pi_s,\lr(\Theta_s),u_s\right)  +\jr^y_s,\qquad {\jr'_s}^{z^j}:= \eta L_{z^j}\left(s,\pi_s,\lr(\Theta_s),u_s\right) + \jr^{z^j}_s.
\end{align*}
The map $\mathcal{M}$ is well-defined since Property $\left(\mathcal{Q}_\gamma\right)$ holds. Note that $\Pi$ is a fixed point of $\mathcal{M}$ if and only if it solves $\Gamma(\gamma+\eta,\xi,\jr)$. Hence, it suffices to show that $\mathcal{M}$ is a contraction for sufficiently small  $\eta$. 

By Lemma~\ref{lem:estimate} that, we know that
\begin{align*}
    \left\| \mathcal{M}\left(\Pi^2\right)- \mathcal{M}\left(\Pi^1\right)\right\|_{\mathbb{X}} \le C\left(L,T,\lambda,\lambda_0,l,l_0,L_m\right) \left\| {\jr'}^2 -{\jr'}^1 \right\|_{\mathbb{J}}.
\end{align*}
Moreover, the Lipschitz continuity of the coefficients in Assumptions~\ref{assump:linear} and \ref{assump:monoto} yields
\begin{align*}
    \left\| {\jr'}^2 -{\jr'}^1 \right\|_{\mathbb{J}} \le C(L,T)\eta \left\|\Pi^2-\Pi^1\right\|_{\mathbb{X}}.
\end{align*}
Combining the two inequalities, we see that for sufficiently small $\eta<\eta_0$ (where $\eta_0$ depends only on $\left(L,T,\lambda,\lambda_0,l,l_0,L_m\right)$), $\mathcal{M}$ is indeed a contraction. This completes the proof.
\end{proof}

We now can prove the well-posedness System \eqref{FBSDE:MFTC} and the solvability of $\left(\mathbf{P}_\text{MFG}\right)$ (i.e., Theorem~\ref{thm:P2}). \\

\textit{Proof of Theorem~\ref{thm:P2}:} 
When $\gamma=0$, the solution of System $\Gamma(\gamma,\xi,\jr)$ is given explicitly by
\begin{equation*}
    \begin{aligned}
        &X_s= \xi+\int_0^s \jr^b_r dr + \int_0^s \jr^\sigma_r dB_r,\qquad Y_s= \jr^g + \int_s^T \jr^f_r dr -\int_s^T Z_r dB_r,\\
        &P_s= \jr^\Phi + \int_s^T \jr^x_r dr -\int_s^T Q_r dB_r, \qquad R_s= - \jr^\varphi -\int_0^s \jr^y_r dr  -\sum_{j=1}^n \int_0^s  \jr^{z^j}_r dB^j_r;
    \end{aligned}
\end{equation*}
and $u_s$ is determined by the equation
\begin{align*}
    b_2(s)^\top P_s+ \sum_{j=1}^n \sigma^j_2(s)^\top Q^j_s -f_4(s)^\top R_s + h_v\left(s,\Theta_s,\lr({ \Theta_s}),u_s\right) =0,
\end{align*}
which is well-defined by the strong convexity of $h$ in the control variable. Hence, Property $\left(\mathcal{Q}_0\right)$ holds. Lemma~\ref{lem:extend} then yields Property $\left(\mathcal{Q}_1\right)$, which in turn implies the well-posedness of System \eqref{FBSDE:MFTC}. Combining this well-posedness result with the sufficiency part of the maximum principle in Theorem~\ref{thm:P1}, we immediately obtain the solvability of $\left(\mathbf{P}_\text{MFG}\right)$. 
\endproof

\footnotesize
\bibliographystyle{acm}
\bibliography{references}
\phantomsection\addcontentsline{toc}{section}{References}\tolerance=500

\end{document}